\documentclass[11pt,a4paper]{article}

\usepackage[margin=27mm]{geometry}
\usepackage{amsmath,amssymb,amsthm,mathtools,mathrsfs}
\usepackage{microtype}
\usepackage{needspace}
\usepackage[hidelinks,unicode]{hyperref}

\usepackage{indentfirst}
\usepackage{enumitem}

\allowdisplaybreaks[2]

\theoremstyle{plain}
\newtheorem{theorem}{Theorem}[section]
\newtheorem{lemma}[theorem]{Lemma}
\newtheorem{proposition}[theorem]{Proposition}
\newtheorem{corollary}[theorem]{Corollary}
\newtheorem{maintheorem}[theorem]{Theorem}
\theoremstyle{definition}
\newtheorem{definition}[theorem]{Definition}

\theoremstyle{remark}
\newtheorem{remark}[theorem]{Remark}
\newcommand{\R}{\mathbb R}
\newcommand{\LN}{\dim_N^{\log}}
\newcommand{\DN}{\dim_N}
\newcommand{\topdim}{\dim_{\mathrm{top}}}
\newcommand{\BD}{\overline{\dim}_{\mathrm B}}
\newcommand{\LBD}{\underline{\dim}_{\mathrm B}}
\newcommand{\diam}{\operatorname{diam}}
\newcommand{\dist}{\operatorname{dist}}
\newcommand{\Lip}{\operatorname{Lip}}
\newcommand{\mesh}{\operatorname{mesh}}
\newcommand{\mult}{\operatorname{mult}}
\newcommand{\len}{\operatorname{length}}
\newcommand{\vol}{\mathcal L}
\newcommand{\SL}{\mathcal S_{\log}}
\title{Logarithmic Nagata Dimension \\ and Almost Bi-Lipschitz Geometry}
\author{Ryo Fukano}
\date{2026/12/24}
\hypersetup{
  pdftitle={Logarithmic Nagata Dimension and Almost Bi-Lipschitz Geometry},
  pdfauthor={Ryo Fukano}
}
\begin{document}
\maketitle
\begin{NoHyper}
\begingroup
\renewcommand{\thefootnote}{}
\endgroup
\end{NoHyper}
\begin{abstract}
We introduce logarithmic Nagata dimension as a dimension adapted to almost bi-Lipschitz geometry, allowing a polylogarithmic loss in the mesh bound defining Nagata dimension.
It is invariant under almost bi-Lipschitz bijections unlike Nagata dimension, which fails to be preserved even in dimension zero.
We prove that this relaxation is essentially minimal among dimensions defined by admissible mesh-control functions.
We characterize it intrinsically by cover refinements and by Lipschitz extension to spheres in finite dimension.
In particular, dimension zero is characterized by the existence of an almost bi-Lipschitz bijection to an ultrametric space.
We also construct a metric space of infinite Nagata dimension but logarithmic Nagata dimension zero.
As an application, we obtain chain-diameter bounds for Mandelbrot percolation and prove that the random set is almost surely null permeable throughout the planar dust regime \(0<p<p_c(M)\), including the previously open range \(1/M<p<p_c(M)\).
\end{abstract}

\section{Introduction}

In recent work \cite[Theorem~1.1]{Fukano2026}, the author proved that a metric space is almost bi-Lipschitz embeddable into a finite-dimensional Euclidean space if and only if it is almost homogeneous.
This result settled an open problem on almost bi-Lipschitz Euclidean embeddings and identified almost homogeneous spaces as a natural class in this setting.
This motivates the development of metric dimensions that are invariant under almost bi-Lipschitz changes of metric.

Nagata dimension can increase from zero to one under an almost
bi-Lipschitz bijection (Corollary~\ref{cor:exact-exponent}).
To define the \emph{logarithmic Nagata dimension} $\LN$
(Definition~\ref{def:logdim}), we replace the mesh bound $Cr$ in the
colored-cover characterization of Nagata dimension
\cite[Proposition~2.5]{LangSchlichenmaier2005} by $CrL(r)^a$, where
$L(r)=1+|\log r|$ and $a\ge0$ is independent of $r$.

Higes \cite[Proposition~6.4 and Definition~6.5]{Higes2006} studied which
maps preserve the dimension associated with a given control semigroup.
We ask how fast the control functions must grow to ensure invariance
under almost bi-Lipschitz bijections. The family of control functions
need not be closed under composition.

\begin{maintheorem}[Invariance and minimality]\label{main:minimal}
$\LN$ is invariant under almost bi-Lipschitz bijections.

Let $\mathcal F$ contain the identity and consist of increasing homeomorphisms
$h:(0,\infty)\to(0,\infty)$ satisfying $h\ge\mathrm{id}$.
Define $\dim_{\mathcal F}$ as in Definition~\ref{def:family}.
Suppose that every almost bi-Lipschitz bijection $X\to Y$ between
doubling spaces satisfies $\dim_{\mathcal F}X=0\iff\dim_{\mathcal F}Y=0$.
Then for every $a\ge0$ there exist $h_a\in\mathcal F$ and $c_a>0$
such that $h_a(r)\ge c_a rL(r)^a$ for all $r>0$.
In particular, $\dim_{\mathcal F}Z\le\LN Z$ for every metric space $Z$.
\end{maintheorem}

Theorem~\ref{main:character} gives logarithmic analogues of the
ultrametric characterization of Nagata dimension zero
\cite[Theorem~3.3]{BDHM2007} and the sphere extension criterion for
spaces of finite Nagata dimension \cite[Theorem~4.1]{BDHM2009}.
Higes~\cite[Theorem~6.9]{Higes2006} treats the ultrametric construction
for control semigroups.
The finiteness assumption in Theorem~\ref{main:character}\textup{(ii)}
is essential for $n\ge1$ (Remark~\ref{rem:expanders}) and unnecessary
for $n=0$ (Proposition~\ref{prop:zero-sphere}).

\begin{maintheorem}[Intrinsic characterizations]\label{main:character}
Let $(X,d)$ be a metric space. Equip $S^n\subset\R^{n+1}$ with the chordal metric.
\begin{enumerate}[label=(\roman*)]
\item $\LN X=0$ if and only if there are an ultrametric $u$ on $X$
and constants $c>0$, $a\ge0$ such that
$cd(x,y)L(d(x,y))^{-a}\le u(x,y)\le d(x,y)$ for all distinct $x,y\in X$.
\item Suppose $\LN X<\infty$. For each integer $n\ge0$, $\LN X\le n$
if and only if there are $C\ge1$ and $a\ge0$ such that, for every
$A\subset X$ and $\lambda>0$, every $\lambda$-Lipschitz map $f:A\to S^n$
extends to $F:X\to S^n$ with $\Lip F\le C\lambda L(\lambda)^a$.
\end{enumerate}
\end{maintheorem}

For $\alpha,\beta\ge0$ and any metric space $X$ with finite
$(\alpha,\beta)$-Assouad dimension $d_A^{\alpha,\beta}(X)$,
Theorem~\ref{thm:almost-assouad-nagata} gives
$\topdim X\le\LN X\le\lfloor d_A^{\alpha,\beta}(X)\rfloor$.
Every $a>0$ occurs as the least one-color control exponent of a countable
compact subset of $\R$ (Corollary~\ref{cor:exact-exponent}).
Theorem~\ref{thm:counterexample} gives a countable compact metric space $X$ with
\[
 N(X,r)\le1+\log^+(1/r)\quad(r>0),\qquad
 d_A^{0,1}(X)=\LN X=0,\qquad \DN X=\infty.
\]
The set of one-color control exponents for this $X$ is $(0,\infty)$.

For planar Mandelbrot percolation $E$, Leobacher et al.~\cite[Remark~1.4]{LRST}
proved null permeability for $p\le1/M$ and asked about permeability
for $1/M<p<p_c(M)$. Their proof uses the criterion of Kalmykov,
Kovalev, and Rajala~\cite[Theorem~1.3]{KKR} for totally disconnected
compact sets of finite length. In the plane, \cite[Theorem~3.16]{LRST}
requires $\DN E=0$. For $1/M<p<p_c(M)$, almost surely on survival, $\DN E=2$ (Proposition~\ref{prop:classical-percolation})
and $\dim_{\mathrm H}E=2+\log_M p>1$
\cite[Section~5]{FraserMiaoTroscheit2018}, so $\mathcal H^1(E)=\infty$.

Write $\Delta_K(r)$ for the supremum of the diameters of the $r$-chain
components of $K$, $K_r$ for its closed $r$-neighborhood and $\LBD$
for lower box dimension.

\begin{maintheorem}[Removability and percolation]\label{main:application}
\begin{enumerate}[label=(\roman*)]
\item A compact set $K\subset\R^d$, $d\ge2$, is null permeable if
\[
 \liminf_{r\downarrow0}
 \frac{\Delta_K(6r)+6r}{r}\,\vol^d(K_r)=0.
\]
In particular, $K$ is null permeable if $K\ne\varnothing$, $\LN K=0$, and $\LBD K<d$.
\item Fix integers $M\ge2$ and $d\ge1$, and let $p\in(0,1)$.
Suppose that Mandelbrot percolation $E=E(M,p)\subset[0,1]^d$ is
almost surely totally disconnected. There are a deterministic constant
$c=c(M,d,p)>0$ and a random variable $C\ge1$ with $\mathbb E e^{cC}<\infty$
such that, on a single event of probability one,
$\Delta_E(r)\le Cr(1+\log(1/r))$ for all $0<r\le1$.
Almost surely on survival, $\LN E=0$ with one-color control exponent one.
For $d\ge2$, $E$ is almost surely null permeable.
If $p>M^{-d}$, then almost surely on survival,
$\Delta_E(r)\asymp r\log(1/r)$ as $r\downarrow0$, with deterministic
comparison constants and a possibly random scale threshold.
\end{enumerate}
\end{maintheorem}

For $p>M^{-d}$, the two-sided bound in \textup{(ii)} and
Lemma~\ref{lem:chain} show that the least one-color control exponent
is $1$ almost surely on survival. For $d\ge2$, we use
$\liminf_{r\downarrow0}L(r)\vol^d(E_r)=0$ almost surely to apply \textup{(i)}.
Corollary~\ref{cor:planar-question} answers the question of Leobacher
et al.\ by proving null permeability.

\section{Preliminaries}

Unless otherwise stated, metric spaces are nonempty, and subsets
carry the induced metric. We allow equality in $\subset$.
All logarithms are natural unless a base is indicated.
We write $\mathbb N_0=\{0,1,\ldots\}$ and $\mathbb N=\{1,2,\ldots\}$.

For a metric space $(X,d)$, $x\in X$, $A,B\subset X$, and $r>0$, write
\[
\begin{aligned}
 B_X(x,r)&=\{y\in X\mid d(x,y)<r\},&
 \overline B_X(x,r)&=\{y\in X\mid d(x,y)\le r\},\\
 d(x,A)&=\inf_{a\in A}d(x,a),&
 \dist(A,B)&=\inf_{a\in A,b\in B}d(a,b).
\end{aligned}
\]
We omit the subscript $X$ when the ambient space is clear.
Write $\diam A=\sup_{a,b\in A}d(a,b)$ and $\dist(x,A)=d(x,A)$.
For subsets of $[0,\infty]$, we use $\sup\varnothing=0$ and
$\inf\varnothing=\infty$.
On $\R^q$, write $|z|$, $|z|_1$, and $\|z\|_\infty$ for the
Euclidean, $\ell_1$, and supremum norms, respectively.

Put $L(t)=1+|\log t|$ and $\log^+t=\max\{\log t,0\}$ for $t>0$.
Thus $L(t^{-1})=L(t)$ and $L(t)=1+\log(1/t)$ for $0<t\le1$.
For nonnegative functions $f,g$ on a common domain, write
$f\lesssim g$ if some constant $C>0$ satisfies $f(t)\le Cg(t)$ for
all $t$, and $f\asymp g$ if $f\lesssim g$ and $g\lesssim f$.
Implicit constants may depend on fixed parameters. In estimates as
$t\downarrow0$, the bounds need hold only for sufficiently small $t>0$.
An \emph{ultrametric} is a metric $u$ satisfying
$u(x,z)\le\max\{u(x,y),u(y,z)\}$ for all $x,y,z$.

For $f:A\to Y$, where $A\subset X$, put
\[
 \Lip(f)=\sup_{\substack{x,y\in A\\x\ne y}}
             \frac{d_Y(f(x),f(y))}{d_X(x,y)}.
\]
For $\lambda\ge0$, $f$ is $\lambda$-Lipschitz if $\Lip(f)\le\lambda$.
A bijection $f:X\to Y$ is \emph{bi-Lipschitz} if
$\Lip(f),\Lip(f^{-1})<\infty$.

\begin{definition}[{\cite[Section~1]{OlsonRobinson2010}}]
For $\delta\ge0$, a bijection $f:X\to Y$ is
\emph{$\delta$-almost bi-Lipschitz} if some $c,C>0$ satisfy
\[
 c\frac{d_X(x,x')}{L(d_X(x,x'))^\delta}
 \le d_Y(f(x),f(x'))\le C d_X(x,x')
 \qquad(x\ne x').
\]
We call $f$ \emph{almost bi-Lipschitz} if it is $\delta$-almost
bi-Lipschitz for some $\delta\ge0$.
\end{definition}

\begin{definition}
For $E\subset X$ and $r>0$, the \emph{covering number} $N_X(E,r)$
is the least number of open $r$-balls centered in $X$ needed to cover
$E$, or $\infty$ if no finite cover exists. Set
$N_X(\varnothing,r)=0$ and $N(X,r)=N_X(X,r)$.
\end{definition}

A metric space $X$ is \emph{totally bounded} if $N(X,r)<\infty$ for every $r>0$.

\begin{definition}
For $K\ge1$, a metric space $X$ is \emph{$K$-doubling} if
$N_X(B_X(x,R),R/2)\le K$ for all $x\in X$ and $R>0$.
We call $X$ \emph{doubling} if $X$ is $K$-doubling for some finite $K$.
\end{definition}

\begin{definition}[{\cite[Definition~2.2]{Fukano2026}}]
Let $M\ge1$ and $s,\alpha,\beta\ge0$.
A metric space $X$ is \emph{$(M,s,\alpha,\beta)$-almost homogeneous}
if
\begin{equation}\label{eq:AH}
 N_X(B_X(x,R),r)\le M(R/r)^s L(R)^\alpha L(r)^\beta
 \qquad(x\in X,\ 0<r<R).
\end{equation}
We call $X$ \emph{almost homogeneous} if such parameters exist.
\end{definition}

If $X$ is $K$-doubling, put $m=\lceil\log_2(R/r)\rceil$ for $0<r<R$.
Iterating the doubling bound gives
\(N_X(B_X(x,R),r) \le N_X(B_X(x,R),2^{-m}R) \le K^m\le K(R/r)^{\log_2K}.\)
Conversely, \eqref{eq:AH} with $\alpha=\beta=0$ gives
$N_X(B_X(x,R),R/2)\le M2^s$ for every $x\in X$ and $R>0$.

\begin{definition}
For an indexed family $\mathcal U=(U_i)_{i\in I}$ of subsets of $X$,
define its \emph{mesh} and \emph{multiplicity} by
\[
 \mesh\mathcal U=\sup_{i\in I}\diam U_i,\qquad
 \mult\mathcal U=\sup_{x\in X}|\{i\in I\mid x\in U_i\}|.
\]
The family $\mathcal U$ is a \emph{cover} of $X$ if $\bigcup_{i\in I}U_i=X$
and an \emph{open cover} if, in addition, each $U_i$ is open.
A cover has \emph{Lebesgue radius} $h>0$ if every ball $B_X(x,h)$
is contained in some $U_i$.
\end{definition}

\begin{definition}
A cover $(V_j)_{j\in J}$ \emph{refines} $(U_i)_{i\in I}$ if each
$V_j$ lies in some $U_i$. It is an \emph{indexed refinement} if
$J=I$ and $V_i\subset U_i$ for every $i\in I$.
\end{definition}

For $r>0$, a subset $S\subset X$ is \emph{$r$-separated} if
$d(x,y)\ge r$ for distinct $x,y\in S$.

\begin{definition}[{\cite[Definition~1.1 and Proposition~2.5]{LangSchlichenmaier2005}}]\label{def:nagata}
A family $\mathcal U=(U_i)_{i\in I}$ is \emph{$r$-separated} if
$\dist(U_i,U_j)>r$ for distinct indices $i,j$.
An \emph{$m$-colored $r$-separated cover} is a cover with a partition
$I=I_1\sqcup\cdots\sqcup I_m$ for which every color class
$(U_i)_{i\in I_j}$ is $r$-separated.
Empty color classes and empty covering members are allowed.
The \emph{Nagata dimension} $\DN X$ is the least $n\in\mathbb N_0$
for which there is a constant $C\ge1$ such that, for every $r>0$,
$X$ has an $(n+1)$-colored $r$-separated cover of mesh at most $Cr$.
We call $C$ a \emph{linear control constant} (in dimension $n$).
If no such $n$ exists, put $\DN X=\infty$.
\end{definition}

Let $(U_i)_{i\in I}$ be an $m$-colored $s$-separated cover of mesh
at most $D$. For $0<2t<s$, put $V_i=\{x\in X\mid d(x,U_i)<t\}$.
Then $\diam V_i\le D+2t$, and $B_X(x,t)\subset V_i$ whenever $x\in U_i$.
For distinct indices $i,j$ of the same color,
$\dist(V_i,V_j)\ge\dist(U_i,U_j)-2t>s-2t$.
Thus $(V_i)_{i\in I}$ is an open cover of multiplicity at most $m$
and Lebesgue radius $t$.
For an ultrametric $u$, the equivalence classes of $u(x,y)\le2r$
form a one-color $r$-separated cover of mesh at most $2r$.
Thus every ultrametric space has Nagata dimension zero.

\begin{definition}[{\cite[Definition~1.6.7]{Engelking1978}}]
The \emph{covering dimension} $\topdim X$ is the least
$n\in\mathbb N_0$ such that every finite open cover of $X$
has a finite open refinement of multiplicity at most $n+1$.
If no such $n$ exists, set $\topdim X=\infty$.
\end{definition}

\section{Logarithmic Nagata dimension}

\begin{definition}\label{def:logdim}
Let $n\in\mathbb N_0$, $C\ge1$, and $a\ge0$. We say that $X$ has
\emph{logarithmic Nagata control in dimension $n$} with constant $C$
and exponent $a$ if, for every $r>0$, $X$ has an $(n+1)$-colored
$r$-separated cover of mesh at most $CrL(r)^a$.
For $n=0$ we also call this \emph{one-color control}.
The \emph{logarithmic Nagata dimension} $\LN X$ is the least $n$
for which such $C$ and $a$ exist. If no such $n$ exists, set $\LN X=\infty$.
\end{definition}

\begin{proposition}\label{prop:basic-logdim}
For a metric space $(X,d)$, a subspace $Y\subset X$, and $c>0$,
\[
 \begin{gathered}
 \LN Y\le\LN X\le\DN X,\qquad \DN Y\le\DN X,\\
 \LN(X,cd)=\LN(X,d),\qquad \DN(X,cd)=\DN(X,d).
 \end{gathered}
\]
For bounded $X$ and fixed $n$ and $a$, it suffices to require the
covers in Definition~\ref{def:logdim} for $0<r<r_0$ with a common
constant $C$ and some $r_0>0$.
\end{proposition}
\begin{proof}
Restricting covers to $Y$ proves subspace monotonicity, and $a=0$
gives $\LN X\le\DN X$. Suppose $(X,d)$ has logarithmic Nagata control
in dimension $n$ with constant $C$ and exponent $a$.
For $r>0$, take a corresponding cover at scale $r/c$.
In the metric $cd$, each color class is $r$-separated and the cover has mesh at most
$CrL(r/c)^a\le C(1+|\log c|)^a rL(r)^a$.
Thus $\LN(X,cd)\le\LN(X,d)$. Applying this inequality to $cd$ with
factor $c^{-1}$ gives equality. Taking $a=0$ gives $\DN(X,cd)=\DN(X,d)$.
If $X$ is bounded, put $C'=\max\{C,\diam X/r_0\}$. For $r\ge r_0$,
the cover $\{X\}$ has mesh $\diam X\le C'rL(r)^a$.
\end{proof}

\begin{proposition}[{cf.~\cite[Proposition~2.2]{LangSchlichenmaier2005}}]\label{prop:topological-bound}
Let $X$ be a metric space and $n\in\mathbb N_0$. Suppose there are $r_0>0$
and $D:(0,r_0)\to[0,\infty)$ with $D(r)\to0$ as $r\downarrow0$ such that
for each $0<r<r_0$, $X$ has an $(n+1)$-colored $r$-separated cover
of mesh at most $D(r)$.
Then $\topdim X\le n$. In particular, $\topdim X\le\LN X$ for every metric space $X$.
\end{proposition}
\begin{proof}
By Vop\v{e}nka's criterion \cite[Section~2]{LangSchlichenmaier2005},
$\topdim X\le n$ if $X$ admits a sequence of open covers $\mathcal V_k$
of multiplicity at most $n+1$ such that $\mathcal V_{k+1}$ refines
$\mathcal V_k$ and $\mesh\mathcal V_k\to0$ as $k\to\infty$.
For $0<r<r_0$, let $\mathcal V(r)$ consist of the open
$r/3$-neighborhoods of the members of a cover as in the hypothesis.
By the observation after Definition~\ref{def:nagata}, $\mathcal V(r)$ has
multiplicity at most $n+1$, mesh at most $D(r)+2r/3$, and Lebesgue radius $r/3$.
Choose $r_k\in(0,r_0)$ with $r_k\downarrow0\ (k\to\infty)$ so that
$D(r_{k+1})+2r_{k+1}/3<r_k/3$.
For each nonempty $V\in\mathcal V(r_{k+1})$, choose $x\in V$.
Then $V\subset B_X(x,r_k/3)\subset U$ for some $U\in\mathcal V(r_k)$.
Thus $\mathcal V(r_{k+1})$ refines $\mathcal V(r_k)$, and
$\mesh\mathcal V(r_k)\le D(r_k)+2r_k/3\to0$ as $k\to\infty$.
The criterion gives $\topdim X\le n$.
Taking $D(r)=CrL(r)^a\to0$ as $r\downarrow0$ gives $\topdim X\le\LN X$.
\end{proof}

\begin{lemma}\label{lem:calculus}
For $a\ge0$, put
\[
 P_a(t)=t(1+a+|\log t|)^a,\qquad
 Q_a(t)=t(1+a+|\log t|)^{-a}\quad(t>0).
\]
The maps $P_a$ and $Q_a$ are increasing homeomorphisms of $(0,\infty)$ onto itself, and
\[
 P_a(t)\asymp tL(t)^a,\quad Q_a(t)\asymp tL(t)^{-a},\quad
 P_a^{-1}(t)\asymp tL(t)^{-a},\quad
 Q_a^{-1}(t)\asymp tL(t)^a.
\]
Given $c,C>0$ and $a,b\ge0$, there is $K=K(c,C,a,b)\ge1$ such that
for all $t,u>0$,
\[
 ctL(t)^{-a}\le u\le CtL(t)^b
 \ \Longrightarrow\ K^{-1}L(t)\le L(u)\le KL(t).
\]
If $m\in\mathbb N$ and $h_i:(0,\infty)\to(0,\infty)$ satisfy
$h_i(t)\le C_itL(t)^{a_i}$ for all $t>0$ and $1\le i\le m$,
where $C_i>0$ and $a_i\ge0$, then there is a constant $C_*>0$
depending only on $(C_i,a_i)_{i=1}^m$ such that
\[
 (h_m\circ\cdots\circ h_1)(t)
 \le C_*tL(t)^{a_1+\cdots+a_m}\qquad(t>0).
\]
\end{lemma}
\begin{proof}
Write $A_a(t)=1+a+|\log t|$.
For $t\ne1$, differentiation shows that both $P_a'(t)$ and
$Q_a'(t)$ are positive, since $A_a(t)>a$.
Both $P_a$ and $Q_a$ are continuous at $1$ and tend to $0$ as
$t\downarrow0$ and to $\infty$ as $t\to\infty$, since exponential
growth dominates powers. Hence $P_a$ and $Q_a$ are increasing homeomorphisms.
The inequalities $L(t)\le A_a(t)\le(1+a)L(t)$ give
$P_a(t)\asymp tL(t)^a$ and $Q_a(t)\asymp tL(t)^{-a}$.

The assumed bounds on $u$ give
\[
 |L(u)-L(t)|\le|\log u-\log t|
 \le\max\{|\log c|,|\log C|\}+\max\{a,b\}\log L(t).
\]
For sufficiently large $L(t)$, the right-hand side is at most $L(t)/2$.
Otherwise, the same estimate bounds $L(u)$ from above, and both
$L(t)$ and $L(u)$ are at least one. Thus $L(u)\asymp L(t)$ uniformly.

In particular, $L(P_a(t))\asymp L(t)\asymp L(Q_a(t))$.
For $s=P_a(t)$, we have $A_a(t)\asymp L(s)$ and hence
$P_a^{-1}(s)=sA_a(t)^{-a}\asymp sL(s)^{-a}$.
Similarly, for $s=Q_a(t)$, we obtain
$Q_a^{-1}(s)=sA_a(t)^a\asymp sL(s)^a$.

Finally, using the monotonicity of $P_{a_2}$ and the logarithmic
comparison gives
\[
 h_2(h_1(t))\le C_2P_{a_2}(C_1P_{a_1}(t))
 \lesssim tL(t)^{a_1+a_2}.
\]
Induction gives the asserted composition bound.
\end{proof}

\begin{theorem}[Almost bi-Lipschitz invariance]\label{thm:invariance}
Suppose that $f:X\to Y$ is a bijection and that, for some $c,C>0$
and $\delta,\eta\ge0$,
\[
 c\frac{d_X(x,x')}{L(d_X(x,x'))^\delta}
 \le d_Y(f(x),f(x'))
 \le C d_X(x,x')L(d_X(x,x'))^\eta
 \qquad(x\ne x').
\]
Then $\LN X=\LN Y$. For each $n\in\mathbb N_0$, if either space has logarithmic Nagata control
in dimension $n$ with exponent $a$, the other has control in the same
dimension with exponent $a+\delta+\eta$. For a $\delta$-almost
bi-Lipschitz bijection, one may take $\eta=0$.
\end{theorem}
\begin{proof}
Since $Q_\delta(t)\le tL(t)^{-\delta}$ and $tL(t)^\eta\le P_\eta(t)$
for $t>0$, the hypothesis and Lemma~\ref{lem:calculus} imply
that the increasing functions
\[
 \Omega(t)=Q_\delta^{-1}(t/c),\qquad \Psi(t)=CP_\eta(t)
 \quad(t>0),\qquad \Omega(0)=\Psi(0)=0
\]
satisfy
\[
 d_X(x,x')\le\Omega(d_Y(f(x),f(x'))),\qquad
 d_Y(f(x),f(x'))\le\Psi(d_X(x,x')),
\]
and $\Omega(t)\asymp tL(t)^\delta$,
$\Psi(t)\asymp tL(t)^\eta$.

Suppose $X$ has logarithmic Nagata control in dimension $n$
with constant $C_X$ and exponent $a$. For $r>0$, put
$t=2\Omega(2r)$ and take an $(n+1)$-colored $t$-separated cover
$\mathcal U$ of $X$ of mesh at most $C_XtL(t)^a$.
Let $U,V\in\mathcal U$ be distinct members of the same color.
For $x\in U$ and $x'\in V$, the inequality $d_Y(f(x),f(x'))\le2r$
would imply $d_X(x,x')\le\Omega(2r)=t/2$, contrary to $\dist(U,V)>t$.
Thus $\dist(f(U),f(V))\ge2r>r$.
By monotonicity of $\Psi$ and Lemma~\ref{lem:calculus},
$\diam f(U)\le\Psi(C_XtL(t)^a)\lesssim rL(r)^{a+\delta+\eta}$
for every $U\in\mathcal U$. Since $f$ is onto, these images cover $Y$.

For $f^{-1}$ the two distance bounds hold with $\Omega$ and $\Psi$
interchanged. Applying the same argument to $f^{-1}$ with
$t=2\Psi(2r)$ transfers control from $Y$ to $X$ with exponent
$a+\eta+\delta$. The constants in both directions are independent
of $r$, so $\LN X=\LN Y$.
\end{proof}

\begin{definition}\label{def:family}
Let $\mathcal H$ consist of all increasing homeomorphisms
$h:(0,\infty)\to(0,\infty)$ with $h\ge\mathrm{id}$.
For $\mathrm{id}\in\mathcal F\subset\mathcal H$, let
$\dim_{\mathcal F}X$ be the least $n\in\mathbb N_0$ for which there
are $h\in\mathcal F$ and $C\ge1$ such that, for every $r>0$, $X$ has an
$(n+1)$-colored $r$-separated cover of mesh at most $Ch(r)$.
If no such $n$ exists, set $\dim_{\mathcal F}X=\infty$.
\end{definition}

The \emph{downward saturation} of $\mathcal F$ is
$\mathcal F^\downarrow=\{g\in\mathcal H\mid g\lesssim h\text{ for some }h\in\mathcal F\}$.
We call $\mathcal F$ \emph{saturated} if $\mathcal F^\downarrow=\mathcal F$.
Since $\mathcal F\subset\mathcal F^\downarrow$ and each bound $C_1g$ with
$g\in\mathcal F^\downarrow$ is dominated by $C_2h$ for some $h\in\mathcal F$,
we have $\dim_{\mathcal F^\downarrow}X=\dim_{\mathcal F}X$.

\begin{proof}[Proof of Theorem~\ref{main:minimal}]
The first assertion follows from Theorem~\ref{thm:invariance}.
Assume that almost bi-Lipschitz bijections between doubling spaces
preserve the condition $\dim_{\mathcal F}=0$.
For $a=0$, the asserted bound holds with $h_0=\mathrm{id}$ and $c_0=1$.
Fix $a>0$.
We use two sequences of blocks in a single space to obtain the same
$h_a$ for small and large $r$.
For integers $k\ge1$, put
\[
 N_k=\lceil k^a\rceil,\qquad
 J_k=\lceil\log_2(N_k+1)\rceil,\qquad
 e_{k,\pm}=e^{\pm4k},\qquad T_{k,\pm}=2^{J_k}e_{k,\pm}.
\]
As $k\to\infty$, the spacings $e_{k,-}$ tend to zero and $e_{k,+}$
tend to infinity. Since
\[
 \frac{N_{k+1}+1}{N_k+1}\longrightarrow1,
 \qquad
 0\le\frac{J_k\log2}{k}
 <\frac{\log(2(N_k+1))}{k}\longrightarrow0
 \qquad(k\to\infty),
\]
we may choose an integer $k_0\ge1$ such that, for every $k\ge k_0$, both
\mbox{$J_{k+1}-J_k\in\{0,1\}$} and \mbox{$J_k\log2\le k$}.
In particular,
\[
 \frac{T_{k+1,+}}{T_{k,+}}\ge e^4>4,
 \qquad \frac{T_{k,-}}{T_{k+1,-}}\ge e^4/2>4,
 \qquad \frac{T_{k_0,+}}{T_{k_0,-}}=e^{8k_0}>4.
\]
For $\lambda=(k,\epsilon)$ with $k\ge k_0$ and $\epsilon\in\{-,+\}$,
write $T_\lambda=T_{k,\epsilon}$ and $e_\lambda=e_{k,\epsilon}$.
The preceding inequalities give $T_\mu>4T_\lambda$ whenever
$T_\mu>T_\lambda$, and all $T_\lambda$ are distinct. Define
\[
 x_{\lambda,i}=T_\lambda+i e_\lambda\quad(0\le i\le N_k),\qquad
 B_\lambda=\{x_{\lambda,0},\ldots,x_{\lambda,N_k}\},\qquad
 X_a=\{0\}\cup\bigcup_\lambda B_\lambda .
\]
The Euclidean metric on $X_a$ is denoted by $d$. Since $N_k<2^{J_k}$,
\[
 B_\lambda\subset[T_\lambda,2T_\lambda],\qquad
 T_{k,-}\le e^{-3k}\longrightarrow0,
 \qquad T_{k,+}\ge e^{4k}\longrightarrow\infty
 \qquad(k\to\infty).
\]
The intervals $[T_\lambda,2T_\lambda]$ are pairwise disjoint.
For distinct $i,j\in\{0,\ldots,N_k\}$ in a fixed block $B_\lambda$, put
\[
 \begin{gathered}
 \ell(i,j)=\min\{m\in\{1,\ldots,J_k\}\mid \lfloor i/2^m\rfloor=\lfloor j/2^m\rfloor\},\\
 u(x_{\lambda,i},x_{\lambda,j})=e_\lambda2^{\ell(i,j)}.
 \end{gathered}
\]
Set $u(x,x)=0$ for all $x$. For $x\in B_\lambda$, put
$u(0,x)=u(x,0)=T_\lambda$. If $y\in B_\mu$ with $\mu\ne\lambda$,
put $u(x,y)=\max\{T_\lambda,T_\mu\}$.
The partitions by $\lfloor i/2^m\rfloor$ coarsen as $m$ increases.
Since $N_k<2^{J_k}$, all indices lie in one part at level $J_k$, so
$\ell(i,j)$ exists. For distinct $i,j,q$, all three indices lie in one
part at level $\max\{\ell(i,j),\ell(j,q)\}$. Thus
$\ell(i,q)\le\max\{\ell(i,j),\ell(j,q)\}$, so $u$ is an ultrametric
on $B_\lambda$. Since $\diam_u B_\lambda\le T_\lambda$, any triangle with
two vertices in $B_\lambda$ and the third outside has two equal longest
sides. The same holds for vertices in three distinct blocks, counting
$\{0\}$ as a block, by the formula for $u$ between blocks.
Hence $u$ is an ultrametric on $X_a$.

To prove doubling, first suppose $0\notin B_u(x,R)$.
Then $x=x_{\lambda,i}$ for some $\lambda=(k,\epsilon)$ and
$R\le T_\lambda$, so $B_u(x,R)\subset B_\lambda$.
If $R\le2e_\lambda$, then $B_u(x,R)=\{x\}$. Otherwise, with
\(m=\max\{j\in\{1,\ldots,J_k\}\mid e_\lambda2^j<R\},\)
we have
\[
 B_u(x,R)=\{x_{\lambda,q}\in B_\lambda\mid \lfloor q/2^m\rfloor=\lfloor i/2^m\rfloor\}.
\]
Partition $B_u(x,R)$ according to $\lfloor q/2^{m-1}\rfloor$, which takes at most two values.
Each nonempty part $A$ satisfies
\(\diam_u A\le e_\lambda2^{m-1}<R/2, \qquad A\subset B_u(z_A,R/2)\quad(z_A\in A).\)
If $0\in B_u(x,R)$, then
\[
 B_u(x,R)=B_u(0,R)=\{0\}\cup\bigcup_{T_\lambda<R}B_\lambda,
 \qquad \#\{\lambda\mid R/2\le T_\lambda<R\}\le1.
\]
Moreover,
\(\bigcup_{\lambda\mid T_\lambda<R/2}B_\lambda\subset B_u(0,R/2).\)
If there is a $\lambda$ with $R/2\le T_\lambda<R$, partition $B_\lambda$
according to $\lfloor i/2^{J_k-1}\rfloor\in\{0,1\}$.
Each part $A$ satisfies $\diam_u A\le T_\lambda/2<R/2$.
Hence every $u$-ball of radius $R$ is covered by at most three
$u$-balls of radius $R/2$.
For the Euclidean metric $d$, partition $(x-R,x+R)$ into five
intervals of length $2R/5$. In each interval meeting $X_a$, center
an $R/2$-ball at a point of the intersection. These balls cover $B_d(x,R)$.

Fix $\lambda=(k,\epsilon)$. For distinct $x=x_{\lambda,i}$ and
$y=x_{\lambda,j}$, the indices $i,j$ lie in a common block of
$2^{\ell(i,j)}$ consecutive integers, so
\[
 e_\lambda\le d(x,y)=e_\lambda|i-j|\le u(x,y)
 \le 2(N_k+1)e_\lambda\le6k^ae_\lambda.
\]
For $\epsilon=-$, $u(x,y)\le T_{k,-}\le e^{-3k}$. For $\epsilon=+$,
$u(x,y)\ge2e^{4k}$. Thus $L(u(x,y))\ge3k$, and
\(u(x,y)\le6L(u(x,y))^a d(x,y).\)
If $x\in B_\lambda$, $y\in B_\mu$ and $T_\lambda<T_\mu$, then
\[
 \tfrac12u(x,y)=T_\mu/2<T_\mu-2T_\lambda\le d(x,y)\le2T_\mu=2u(x,y).
\]
Also $u(0,x)\le d(0,x)\le2u(0,x)$. Therefore
\begin{equation}\label{eq:test-abl}
 \frac{u(x,y)}{6L(u(x,y))^a}\le d(x,y)\le2u(x,y)
 \qquad(x,y\in X_a,\ x\ne y).
\end{equation}

Since $u$ is an ultrametric and $\mathrm{id}\in\mathcal F$,
$\dim_{\mathcal F}(X_a,u)=\DN(X_a,u)=0$. By \eqref{eq:test-abl},
the identity $(X_a,u)\to(X_a,d)$ is $a$-almost bi-Lipschitz.
The invariance hypothesis gives $\dim_{\mathcal F}(X_a,d)=0$.
Fix $h_a\in\mathcal F$ and $C\ge1$ such that for every $r>0$
there is an $r$-separated cover of $(X_a,d)$ of mesh at most $Ch_a(r)$.
For $\lambda=(k,\epsilon)$, take such a cover at $r=2e_\lambda$.
Since consecutive points of $B_\lambda$ are at distance $e_\lambda$,
one member $U$ contains $B_\lambda$. Hence
\[
 Ch_a(2e_\lambda)\ge\diam_d U
 \ge d(x_{\lambda,0},x_{\lambda,N_k})
 =N_ke_\lambda\ge k^ae_\lambda.
\]
For either sign, $L(2e_{k,\pm})\le6k$. Thus, with $A=(2C6^a)^{-1}$,
$h_a(2e_{k,\pm})\ge A(2e_{k,\pm})L(2e_{k,\pm})^a$.
Take $\epsilon=-$ for $0<r\le2e_{k_0,-}$ and $\epsilon=+$ for
$r\ge2e_{k_0,+}$. In either case, let $s$ be the largest
$2e_{k,\epsilon}\le r$ with $k\ge k_0$. Then $s\le r<e^4s$ and
$L(r)\le L(s)+4\le5L(s)$. Since $h_a$ is increasing,
\[
 h_a(r)\ge h_a(s)\ge AsL(s)^a\ge Ae^{-4}5^{-a}rL(r)^a.
\]
For $2e_{k_0,-}\le r\le2e_{k_0,+}$, we have
$L(r)\le1+\log2+4k_0$ and $h_a(r)\ge r$. Thus we may take
$c_a=\min\{Ae^{-4}5^{-a},(1+\log2+4k_0)^{-a}\}>0$.

Finally, let $Z$ be a metric space with $n=\LN Z<\infty$ and choose
a control constant $C_0$ and exponent $b$ in dimension $n$. Since
$C_0rL(r)^b\le(C_0/c_b)h_b(r)$ for all $r>0$, the same covers give
$\dim_{\mathcal F}Z\le n$. If $\LN Z=\infty$, the inequality is automatic.
\end{proof}

For $b>0$ and $h\in\mathcal H$, put $(\mathcal D_bh)(r)=bh(r/b)$ and define
\[
 \SL=\{h\in\mathcal H\mid h\lesssim P_a\text{ for some }a\ge0\}.
\]
\begin{corollary}
The family $\SL$ is closed under composition and dilations $\mathcal D_b$,
and $\dim_{\SL}X=\LN X$. Among saturated families containing the identity
and satisfying the invariance hypothesis of Theorem~\ref{main:minimal},
$\SL$ is the smallest.
\end{corollary}
\begin{proof}
By definition, $\SL^\downarrow=\SL$.
For $h,g\in\SL$, the composition estimate in Lemma~\ref{lem:calculus}
gives $g\circ h\in\SL$.
For dilation closure, fix $h\in\SL$ with
$h(r)\le C_hrL(r)^a$ for all $r>0$, where $C_h\ge1$ and $a\ge0$.
For every $b>0$,
\[
 (\mathcal D_b h)(r)=b h(r/b) \le C_h rL(r/b)^a \le C_h(1+|\log b|)^a rL(r)^a.
\]
Since $\mathcal D_b h\in\mathcal H$, this gives $\mathcal D_b h\in\SL$.
For each $a\ge0$, $rL(r)^a\le P_a(r)$ and $P_a\in\SL$, so
$\dim_{\SL}X\le\LN X$. Conversely, each $h\in\SL$ satisfies
$h(r)\lesssim rL(r)^a$ for some $a\ge0$ by Lemma~\ref{lem:calculus}.
Hence $\dim_{\SL}X=\LN X$, so Theorem~\ref{thm:invariance} gives
invariance. If $\mathcal F$ is saturated and satisfies the hypotheses
of Theorem~\ref{main:minimal}, then for each $g\in\SL$ we can choose
$a\ge0$ by Lemma~\ref{lem:calculus} and $h_a\in\mathcal F$ by
Theorem~\ref{main:minimal} such that $g(r)\lesssim rL(r)^a\lesssim h_a(r)$.
Thus $g\in\mathcal F^\downarrow=\mathcal F$.
\end{proof}

\begin{corollary}\label{cor:exact-exponent}
For every $a>0$ there is a countable compact set $Y_a\subset\R$
whose least one-color control exponent is $a$. In particular,
$\LN Y_a=0$ and $\DN Y_a=1$. Moreover, $Y_a$ is the image of a compact
ultrametric space under an $a$-almost bi-Lipschitz bijection.
\end{corollary}
\begin{proof}
With the notation from the proof of Theorem~\ref{main:minimal}, put
\(Y_a=\{0\}\cup\bigcup_{k\ge k_0}B_{(k,-)}.\)
Each $B_{(k,-)}$ is finite. For $x\in B_{(k,-)}$,
$d(0,x)\le2T_{k,-}$ and $u(0,x)=T_{k,-}\le e^{-3k}$.
Thus both distances tend to zero uniformly on $B_{(k,-)}$ as
$k\to\infty$, so $Y_a$ is countable and compact in both metrics.
The restriction of $u$ to $Y_a$ is an ultrametric, and by
\eqref{eq:test-abl} the identity $(Y_a,u)\to(Y_a,d)$ is $a$-almost
bi-Lipschitz.
Since $\DN(Y_a,u)=0$, Theorem~\ref{thm:invariance} gives one-color
control on $(Y_a,d)$ with exponent $a$.
To prove optimality, suppose $(Y_a,d)$ has one-color control with
exponent $b\ge0$ and constant $C$. For each $k\ge k_0$, take
such a cover at $r_k=2e^{-4k}$. Consecutive points of $B_{(k,-)}$
are at distance $e^{-4k}<r_k$, so a single covering member contains
the entire block. Consequently
\[
 k^ae^{-4k}\le N_ke^{-4k}=\diam_d B_{(k,-)}
 \le Cr_kL(r_k)^b\le2C6^b k^be^{-4k}.
\]
If $b<a$, then $k^{a-b}\to\infty$ as $k\to\infty$, contradicting
$k^{a-b}\le2C6^b$. Hence $b\ge a>0$, so $\DN Y_a>0$.
Since $Y_a\subset\R$, Propositions~\ref{prop:basic-logdim}
and~\ref{prop:euclidean-dimensions} give $\DN Y_a\le\DN\R=1$.
\end{proof}

\section{Characterizations of the dimension}

\begin{definition}
For $r>0$, an \emph{$r$-chain} in $X$ is a finite sequence
$x_0,\ldots,x_k\in X$, $k\in\mathbb N_0$, with
$d(x_{j-1},x_j)\le r$ for $1\le j\le k$.
Write $x\sim_r y$ if an $r$-chain joins $x$ to $y$.
A chain with $k=0$ gives reflexivity, reversal gives symmetry, and
concatenation gives transitivity. Thus $\sim_r$ is an equivalence relation.
Its classes are the \emph{$r$-chain components} of $X$.
Allowing $X=\varnothing$, put $\Delta_X(r)=\sup\{\diam C\mid C\in X/{\sim_r}\}$.
\end{definition}

For $Y\subset X$ and $0<r\le s$, every $r$-chain in $Y$ is an $s$-chain
in $X$. Hence $\Delta_Y(r)\le\Delta_X(s)$.

\begin{lemma}\label{lem:chain}
For each $a\ge0$, $X$ has one-color control with exponent $a$ if and
only if there is a constant $C\ge1$ such that
$\Delta_X(r)\le CrL(r)^a$ for every $r>0$.
\end{lemma}
\begin{proof}
Suppose $X$ has one-color control with constant $C$ and exponent $a$.
For each $r>0$, take a corresponding cover at scale $r$. Consecutive
points of an $r$-chain cannot lie in distinct members, so each
$r$-chain component lies in one member. Thus $\Delta_X(r)\le CrL(r)^a$.

Conversely, assume the bound on $\Delta_X$. No step of length at most
$2r$ can join distinct $2r$-chain components. Thus these components
are at pairwise distances at least $2r>r$ and cover $X$ with mesh
$\Delta_X(2r)\le2C(1+\log2)^a rL(r)^a$.
\end{proof}

\begin{theorem}[{cf.~\cite[Theorem~6.9]{Higes2006} and \cite[Theorem~3.3]{BDHM2007}}]
For a metric space $(X,d)$, the following are equivalent.
\begin{enumerate}[label=(\roman*)]
\item $\LN(X,d)=0$.
\item There exist an ultrametric $u$ on $X$ and constants $c>0$ and
$a\ge0$ such that $cd(x,y)L(d(x,y))^{-a}\le u(x,y)\le d(x,y)$
for all distinct $x,y\in X$.
\item For some ultrametric space $U$, there is an almost bi-Lipschitz
bijection from $(X,d)$ to $U$ or from $U$ to $(X,d)$.
\end{enumerate}
Whenever these conditions hold, one may take $u$ in \textup{(ii)} to be
the canonical chain ultrametric
\[
 u(x,y)=\inf\left\{\max_{1\le j\le k}d(x_{j-1},x_j)\,\middle|\,
 k\ge1,\ x_0,\ldots,x_k\in X,\ x_0=x,\ x_k=y\right\}.
\]
Among the ultrametrics on $X$ dominated by $d$, $u$ is the largest.
\end{theorem}
\begin{proof}
Assume \textup{(i)}. We first show that $u$ is an ultrametric.
Reversing chains gives symmetry, and one-step chains give
$0\le u\le d$, so $u(x,x)=0$.
For each $r>u(x,y)$, an $r$-chain joins $x$ to $y$ by the definition
of the infimum. If $r>\max\{u(x,y),u(y,z)\}$, concatenating two such
chains at $y$ gives $u(x,z)\le r$. Letting
$r\downarrow\max\{u(x,y),u(y,z)\}$ gives the strong triangle inequality.

By Lemma~\ref{lem:chain}, there are $C\ge1$ and $a\ge0$ such that
$d(x,y)\le\Delta_X(r)\le CrL(r)^a\le CP_a(r)$ whenever $r>u(x,y)$.
Extend $P_a$ continuously to zero by $P_a(0)=0$. Letting
$r\downarrow u(x,y)$ gives $d(x,y)\le CP_a(u(x,y))$.
Thus $u(x,y)=0$ implies $x=y$, so $u$ is an ultrametric.
For $x\ne y$, Lemma~\ref{lem:calculus} gives
$u(x,y)\ge P_a^{-1}(d(x,y)/C)\ge c\,d(x,y)L(d(x,y))^{-a}$
with $c>0$ independent of $x,y$. This proves \textup{(ii)}.

Let $v$ be an ultrametric on $X$ with $v\le d$. For any $r>u(x,y)$,
applying the strong triangle inequality for $v$ along an $r$-chain
from $x$ to $y$ gives $v(x,y)\le r$. Letting $r\downarrow u(x,y)$ gives $v\le u$.

Under \textup{(ii)}, the identity $(X,d)\to(X,u)$ is $a$-almost bi-Lipschitz, proving \textup{(iii)}.
Conversely, either bijection in \textup{(iii)} gives \textup{(i)} by
Theorem~\ref{thm:invariance}, since every ultrametric space has
Nagata dimension zero.
\end{proof}

\begin{lemma}\label{lem:coloring}
Let $q\ge1$ be an integer, and let $h>0$ and $M\ge0$. An open cover $(V_i)_{i\in I}$ of $X$ with
multiplicity at most $q$, mesh at most $M$, and Lebesgue radius $h$
admits a $q$-colored $\kappa_q h$-separated refinement of mesh at most $M$,
where $\kappa_q=1/(2q)$.
\end{lemma}
\begin{proof}
Put $f_i(x)=\min\{h,d(x,X\setminus V_i)\}$. Each $f_i$ is
$1$-Lipschitz, and $f_i(x)>0$ exactly when $x\in V_i$.
At most $q$ values are positive at each $x$.
Since $B_X(x,h)\subset V_i$ for some $i$, we have $\max_i f_i(x)=h$.

For each $\sigma\subset I$ with $1\le\#\sigma\le q$, set
\[
 W_\sigma=\left\{x\in X\,\middle|\,
 \min_{i\in\sigma}f_i(x)-\sup_{j\in I\setminus\sigma} f_j(x)\ge h/q\right\}.
\]
Color $W_\sigma$ by $\#\sigma$.
We have $W_\sigma\subset\bigcap_{i\in\sigma} V_i$, so $\diam W_\sigma\le M$.
For fixed $x$, order the indices with $f_i(x)>0$ as $i_1,\ldots,i_\ell$
so that $b_k=f_{i_k}(x)$ satisfies $b_1\ge\cdots\ge b_\ell$.
Set $b_{\ell+1}=0$.
Since $\sum_{k=1}^\ell(b_k-b_{k+1})=b_1=h$, choose $k$ with
$b_k-b_{k+1}\ge h/\ell\ge h/q$. For $\sigma=\{i_1,\ldots,i_k\}$,
the minimum over $\sigma$ is $b_k$ and the supremum over $I\setminus\sigma$
is $b_{k+1}$. Hence $x\in W_\sigma$.

If $\sigma\ne\tau$ and $\#\sigma=\#\tau$, take
$i\in\sigma\setminus\tau$ and $j\in\tau\setminus\sigma$.
For $x\in W_\sigma$ and $y\in W_\tau$,
\[
 2h/q\le f_i(x)-f_j(x)+f_j(y)-f_i(y)
 \le |f_i(x)-f_i(y)|+|f_j(x)-f_j(y)|\le 2d(x,y).
\]
Thus $\dist(W_\sigma,W_\tau)\ge h/q>\kappa_q h$.
\end{proof}
\begin{theorem}[{cf.~\cite[Corollary~4.3]{Licht2024}}]\label{thm:refinement}
For any metric space $X$ and integer $n\ge0$, the following are equivalent.
\begin{enumerate}[label=(\roman*)]
\item $\LN X\le n$.
\item There exist $c>0$ and $a\ge0$ such that for every $R>0$,
each open cover of $X$ with Lebesgue radius $R$ has an open refinement
of multiplicity at most $n+1$ and Lebesgue radius $cRL(R)^{-a}$.
\end{enumerate}
\end{theorem}
\begin{proof}
Assume (i), with control constant $C$ and exponent $a$.
For $t>0$, take an $(n+1)$-colored $4t$-separated cover $\mathcal U(t)$
with mesh at most $4CtL(4t)^a$. For each $U\in\mathcal U(t)$, put
$V_U=\{x\in X\mid d(x,U)<t\}$ and let $\mathcal V(t)=(V_U)_{U\in\mathcal U(t)}$.
By the observation after Definition~\ref{def:nagata}, $\mathcal V(t)$ has
multiplicity at most $n+1$, Lebesgue radius $t$, and
\[
 \mesh\mathcal V(t)\le4CtL(4t)^a+2t\le K_0P_a(t),
 \qquad K_0=4C(1+\log4)^a+2.
\]
Let $\mathcal W$ be the prescribed open cover with Lebesgue radius $R$.
Choose $K>K_0$ and set $t=P_a^{-1}(R/K)$.
Since $\mesh\mathcal V(t)\le(K_0/K)R<R$, for each nonempty $V_U$
and any $z_U\in V_U$ we have
$V_U\subset B_X(z_U,R)\subset W_U$ for some $W_U\in\mathcal W$.
Thus $\mathcal V(t)$ refines $\mathcal W$, and
$t\ge cRL(R)^{-a}$ by Lemma~\ref{lem:calculus}.

Conversely, fix $R>0$. The open cover $\{B_X(x,2R)\mid x\in X\}$
has Lebesgue radius $R$. By (ii) it has an open refinement $\mathcal V_R$
with multiplicity at most $q=n+1$ and Lebesgue radius $cRL(R)^{-a}$.
Each member of $\mathcal V_R$ lies in a $2R$-ball. Lemma~\ref{lem:coloring}
therefore gives a $q$-colored $c\kappa_qRL(R)^{-a}$-separated refinement
of mesh at most $4R$. Given $r>0$, take $R=Q_a^{-1}(2r/(c\kappa_q))$.
Since $c\kappa_qRL(R)^{-a}\ge c\kappa_q Q_a(R)=2r$, each color class
is $r$-separated. Lemma~\ref{lem:calculus} gives $4R\lesssim rL(r)^a$.
\end{proof}

\begin{lemma}\label{lem:indexed-refinement}
Let $\mathcal W=(W_j)_{j\in J}$ be an open refinement of an indexed open
cover $(U_i)_{i\in I}$. If $\mult\mathcal W\le q$ and $\mathcal W$ has
Lebesgue radius $h$, then $(U_i)_{i\in I}$ has an indexed open
refinement $(V_i)_{i\in I}$ of multiplicity at most $q$ and Lebesgue radius $h$.
\end{lemma}
\begin{proof}
Choose $\phi:J\to I$ with $W_j\subset U_{\phi(j)}$ for every $j\in J$.
Put $V_i=\bigcup_{j\mid \phi(j)=i}W_j$. Then $V_i$ is open and contained
in $U_i$. Each ball of radius $h$ lies in some $W_j\subset V_{\phi(j)}$,
and $\{i\mid x\in V_i\}=\phi(\{j\mid x\in W_j\})$ has at most $q$ elements.
\end{proof}

\begin{definition}
For $n\in\mathbb N_0$, equip $S^n=\{z\in\R^{n+1}\mid |z|=1\}$
with the chordal metric. We say that $E_n(X)$ holds if there exist
$C\ge1$ and $a\ge0$ such that, for every $A\subset X$ and $\lambda>0$,
every $\lambda$-Lipschitz map $f:A\to S^n$ extends to $F:X\to S^n$
with $\Lip F\le C\lambda L(\lambda)^a$.
\end{definition}

\begin{definition}
For $n\in\mathbb N_0$, we say that $T_n(X)$ holds if there exist
$c>0$ and $a\ge0$ such that, for every $R>0$, every
indexed open cover $(U_0,\ldots,U_{n+1})$ with Lebesgue radius $R$
has an indexed open refinement $(V_0,\ldots,V_{n+1})$ with
multiplicity at most $n+1$ and Lebesgue radius $cRL(R)^{-a}$.
\end{definition}

We say that $E_n(X)$ or $T_n(X)$ holds \emph{with exponent $b$}
if the corresponding estimate holds with $a=b$.

For each integer $q\ge2$, index the coordinates of $\R^q$ by $0,\ldots,q-1$ and write
\[
 \Delta^{q-1}=\{z\in[0,1]^q\mid \textstyle\sum_i z_i=1\},\qquad
 \partial\Delta^{q-1}=\{z\in\Delta^{q-1}\mid \min_i z_i=0\}.
\]
Equip $\Delta^{q-1}$ and $\partial\Delta^{q-1}$ with the $\ell_1$ metric.

\begin{proposition}\label{prop:finite-sphere}
For every metric space $X$, integer $n\ge0$, and $b\ge0$,
$E_n(X)$ holds with exponent $b$ if and only if $T_n(X)$ holds
with the same exponent.
\end{proposition}
\begin{proof}
Put $q=n+2$ and $\Delta=\Delta^{q-1}$. Identify $S^n$ with
the Euclidean unit sphere in $\{z\in\R^q\mid \sum_i z_i=0\}$.
For $o=(1/q,\ldots,1/q)$, the maps
\[
 u\longmapsto o+\frac{u}{q\max_i(-u_i)},\qquad
 z\longmapsto\frac{z-o}{|z-o|}
\]
are inverse bijections between $S^n$ and $\partial\Delta$.
Their denominators are Lipschitz and bounded away from zero on their respective compact domains,
so both maps are Lipschitz by equivalence of norms.
Let $B\ge1$ bound both Lipschitz constants. Suppose $E_n(X)$ holds
with constant $C$ and exponent $b$. Given a $\lambda$-Lipschitz map
$f:A\to\partial\Delta$ with $A\subset X$ and $\lambda>0$, compose $f$
with the second map and apply $E_n(X)$ at $B\lambda$. Composing the
resulting extension with the first map gives an extension of $f$ to $X$
with Lipschitz constant at most
$CB^2\lambda L(B\lambda)^b\le CB^2(1+\log B)^b\lambda L(\lambda)^b$.
Interchanging the maps gives the converse, so we may use $\partial\Delta$
as the target in $E_n(X)$ without changing the exponent.

Given an indexed open cover $(U_i)_{i=0}^{q-1}$ with Lebesgue radius $R$,
put
\[
 w_i(x)=\min\{R,d(x,X\setminus U_i)\},\qquad
 w=(w_i)_{i=0}^{q-1},\qquad \phi(x)=\frac{w(x)}{|w(x)|_1}.
\]
At each $x$, some $U_i$ contains $B_X(x,R)$, so $w_i(x)=R$ and
$|w(x)|_1\ge R$. For every $i$, openness of $U_i$ implies that
$\phi_i(x)>0$ exactly when $x\in U_i$. Applying the triangle inequality with intermediate point
$w(y)/|w(x)|_1$ gives
\[
 |\phi(x)-\phi(y)|_1
 \le\frac{|w(x)-w(y)|_1+\bigl||w(x)|_1-|w(y)|_1\bigr|}{|w(x)|_1}
 \le\frac{2q}{R}d(x,y),
\]
where the last step uses the reverse triangle inequality and
$\Lip(w_i)\le1$ for every $i$.

Assume $E_n(X)$ with exponent $b$. Apply the extension property with
target $\partial\Delta$ and $\lambda=2q/R$ to
$\phi|_{\phi^{-1}(\partial\Delta)}$.
Since $L(2q/R)\le(1+\log(2q))L(R)$, we obtain an extension
$G:X\to\partial\Delta$ with $\Lip(G)\le DL(R)^b/R$ for some
$D\ge1$ independent of the cover and $R$. Set $V_i=\{x\in X\mid G_i(x)>0\}$.
If $x\notin U_i$, then $\phi_i(x)=0$, so $G(x)=\phi(x)$ and $x\notin V_i$.
Thus $V_i$ is open and $V_i\subset U_i$. At each $x$, at most $q-1$ coordinates of
$G(x)$ are positive. Since their sum is one, some $G_i(x)$ is at
least $1/(q-1)$. For $d(x,y)<R/((q-1)DL(R)^b)$, we have
$G_i(y)\ge G_i(x)-\Lip(G)d(x,y)>0$.
Thus $(V_i)$ has multiplicity at most $q-1$ and Lebesgue radius
$R/((q-1)DL(R)^b)$, proving $T_n(X)$ with exponent $b$.

Conversely, assume $T_n(X)$ with constant $c$ and exponent $b$.
Let $f:A\to\partial\Delta$ be $\lambda$-Lipschitz, where $\lambda>0$.
If $A=\varnothing$, use a constant extension. Otherwise, extend each
coordinate by $F_i(x)=\inf_{z\in A}(f_i(z)+\lambda d(x,z))$.
Each $F_i$ is $\lambda$-Lipschitz, so $F=(F_i)$ is
$\sqrt q\,\lambda$-Lipschitz in the Euclidean norm. Let $g:X\to\Delta$
be the composition of $F$ with the Euclidean nearest-point projection
onto $\Delta$. Then $g|_A=f$. Since the projection is nonexpansive and
$|z|_1\le\sqrt q\,|z|$, we have $\Lip(g)\le q\lambda$ in the $\ell_1$ metric.
For each $x$ choose $i$ with $g_i(x)\ge1/q$. If
$d(x,y)<1/(2q^2\lambda)$, then
$g_i(y)\ge g_i(x)-q\lambda d(x,y)>1/(2q)$.
Thus $(U_i)$, where $U_i=\{x\in X\mid g_i(x)>1/(2q)\}$, is an open cover of $X$
with Lebesgue radius $R=1/(2q^2\lambda)$.
By $T_n(X)$, choose an indexed open refinement $(V_i)$ of $(U_i)$
with multiplicity at most $q-1$ and Lebesgue radius $h=cRL(R)^{-b}$.
Define $\psi:X\to\Delta$ by the formula for $\phi$ with $V_i$ and $h$
in place of $U_i$ and $R$. Then $\Lip(\psi)\le2q/h$ and
$\{x\in X\mid\psi_i(x)>0\}=V_i$. By the multiplicity bound, $\psi(X)\subset\partial\Delta$.

Write $\mathbf 1=(1,\ldots,1)$ and set, pointwise on $X$,
\[
 t=\min_i g_i,\qquad \chi=\max\{1-2qt,0\},\qquad
 v=\chi(g-t\mathbf 1),\qquad G=v+(1-|v|_1)\psi.
\]
Each coordinate of $v$ is nonnegative, and
$|v|_1=\chi(1-qt)\le1$. Thus $G$ takes values in $\Delta$.
On $A$ we have $t=0$ and $\chi=1$, so $v=f$ and $|v|_1=1$.
Hence $G|_A=f$. If $\chi(x)=0$, then $G(x)=\psi(x)\in\partial\Delta$.
If $\chi(x)>0$, choose $i$ with $g_i(x)=t(x)<1/(2q)$.
Then $v_i(x)=0$ and $x\notin U_i$. Since $V_i\subset U_i$, we have
$\psi_i(x)=0$ as well. Hence $G_i(x)=0$, so $G(X)\subset\partial\Delta$.

Since each $g_i$ is $q\lambda$-Lipschitz, so is their minimum $t$.
It follows that $\Lip(\chi)\le2q^2\lambda$. Using $0\le\chi\le1$
and $|g-t\mathbf 1|_1=1-qt\le1$, we obtain
\[
 \Lip(v)\le\Lip(\chi)+\Lip(g)+q\Lip(t)
 \le2q^2\lambda+q\lambda+q^2\lambda=(3q+1)q\lambda.
\]
Since $0\le1-|v|_1\le1$, $\Lip(1-|v|_1)\le\Lip(v)$, and $|\psi|_1=1$,
we have $\Lip(G)\le2\Lip(v)+\Lip(\psi)\le2(3q+1)q\lambda+2q/h$.
Substituting $h=cRL(R)^{-b}$ and $R=1/(2q^2\lambda)$ gives
$2q/h=(4q^3/c)\lambda L(R)^b$. Since
$L(R)\le(1+\log(2q^2))L(\lambda)$ and $L(\lambda)\ge1$, we obtain
$\Lip(G)\le C'\lambda L(\lambda)^b$ with $C'$ depending only on $q,c,b$.
Thus $E_n(X)$ holds with exponent $b$.
\end{proof}

\Needspace{5\baselineskip}
\begin{lemma}\label{lem:upward}
If $E_n(X)$ holds with exponent $b$, then $E_{n+1}(X)$ holds
with the same exponent.
\end{lemma}
\begin{proof}
By Proposition~\ref{prop:finite-sphere}, it suffices to deduce $T_{n+1}(X)$
from $T_n(X)$ with exponent $b$. Fix a constant $c$ for $T_n(X)$,
decreasing it if necessary so that $0<c\le1/2$.
Let $(W_i)_{i=0}^{n+2}$ be an indexed open cover of $X$ with Lebesgue
radius $R>0$. Set
\[
 D=\{x\in X\mid d(x,X\setminus W_{n+2})>R/2\},\qquad
 U_i=W_i\cup D\quad(0\le i\le n+1).
\]
If $B_X(x,R)\subset W_{n+2}$, then
$d(z,X\setminus W_{n+2})\ge R-d(x,z)>R/2$ for $z\in B_X(x,R/2)$,
so $B_X(x,R/2)\subset D$. Otherwise $B_X(x,R)\subset W_i$ for some
$i\le n+1$. Thus $(U_i)$ is an open cover with Lebesgue radius $R/2$.
Apply $T_n(X)$ to obtain an indexed open refinement $(V_i)$
of multiplicity at most $n+1$ and Lebesgue radius
$h=(cR/2)L(R/2)^{-b}\le R/4$.

The indexed open refinement
$(V_0\cap W_0,\ldots,V_{n+1}\cap W_{n+1},W_{n+2})$ of $(W_i)$
has multiplicity at most $n+2$. To verify that $h$ is a Lebesgue radius,
suppose $B_X(x,h)\not\subset W_{n+2}$ and choose
$y\in B_X(x,h)\setminus W_{n+2}$. For every $z\in B_X(x,h)$,
$d(z,y)<2h\le R/2$, so $B_X(x,h)\cap D=\varnothing$.
Choose $i$ with $B_X(x,h)\subset V_i$. Since $V_i\subset W_i\cup D$,
we have $B_X(x,h)\subset V_i\cap W_i$.
The bound $h\ge cRL(R)^{-b}/(2(1+\log2)^b)$ proves $T_{n+1}(X)$
with exponent $b$.
\end{proof}

\begin{lemma}\label{lem:descent}
Let $m\ge1$ be an integer. Suppose $X$ has logarithmic Nagata control in
dimension $m$ with control constant $C_0$ and exponent $a$.
If $E_{m-1}(X)$ holds with exponent $b$, then $X$ has logarithmic
Nagata control in dimension $m-1$ with exponent $a+b$.
\end{lemma}
\begin{proof}
By Proposition~\ref{prop:finite-sphere}, $T_{m-1}(X)$ holds with
exponent $b$ and some $0<c\le1$. Fix $r>0$ and take a
$(m+1)$-colored $4r$-separated cover $(U_v)_{v\in I}$ of mesh at most
$4C_0rL(4r)^a$, with color classes $I=\bigsqcup_{j=0}^m I_j$.
Put
\[
 W_v=\{x\in X\mid d(x,U_v)<r\},\qquad O_j=\bigcup_{v\in I_j} W_v.
\]
By the observation after Definition~\ref{def:nagata} with $s=4r$ and
$t=r$, the open cover $(W_v)$ has Lebesgue radius $r$ and mesh at most
$4C_0rL(4r)^a+2r\le C_1rL(r)^a$, where $C_1=4C_0(1+\log4)^a+2$.
Moreover, $\dist(W_v,W_w)>2r$ for distinct $v,w\in I_j$.
The cover $(O_0,\ldots,O_m)$ also has Lebesgue radius $r$.
Apply $T_{m-1}(X)$ to $(O_0,\ldots,O_m)$ to obtain an indexed open
refinement $(V_0,\ldots,V_m)$ of multiplicity at most $m$ and
Lebesgue radius $h=crL(r)^{-b}\le r$.

For $v\in I_j$ put $A_v=V_j\cap W_v$. Each $x\in V_j\subset O_j$
lies in exactly one $W_v$ with $v\in I_j$. Thus
$\#\{v\mid x\in A_v\}=\#\{j\mid x\in V_j\}\le m$.
Given $x$, choose $j$ with $B_X(x,h)\subset V_j$.
Since $\diam B_X(x,h)\le2h\le2r$, the ball meets exactly one
$W_v$ with $v\in I_j$. Hence $B_X(x,h)\subset A_v$.
The open cover $(A_v)$ therefore has Lebesgue radius $h$
and mesh at most $C_1rL(r)^a$.

Lemma~\ref{lem:coloring} gives an $m$-colored refinement of $(A_v)$ with separation
parameter $\kappa_m h\ge c\kappa_m Q_b(r)$. For a prescribed $s>0$,
take $r=Q_b^{-1}(2s/(c\kappa_m))$. Then $\kappa_m h\ge2s$.
By Lemma~\ref{lem:calculus}, $r\asymp sL(s)^b$ and $L(r)\asymp L(s)$,
so the mesh of the refinement is at most $C_1rL(r)^a\le C_2sL(s)^{a+b}$ uniformly in $s$.
\end{proof}
\begin{theorem}[{cf.~\cite[Theorem~4.1]{BDHM2009}}]\label{thm:sphere-main}
If $\LN X<\infty$, then for every integer $n\ge0$,
$\LN X\le n$ if and only if $E_n(X)$ holds.
\end{theorem}
\begin{proof}
If $\LN X\le n$, Theorem~\ref{thm:refinement} and
Lemma~\ref{lem:indexed-refinement} give $T_n(X)$.
Proposition~\ref{prop:finite-sphere} then gives $E_n(X)$.

Conversely, suppose $E_n(X)$ holds and put $M=\LN X<\infty$.
If $M>n$, then $M-1-n$ applications of Lemma~\ref{lem:upward} give
$E_{M-1}(X)$. Since $\LN X=M$, Lemma~\ref{lem:descent} gives
$\LN X\le M-1$, a contradiction.
\end{proof}

\Needspace{6\baselineskip}
\begin{proposition}[{cf.~\cite[Theorem~4.5]{BDHM2009}}]\label{prop:zero-sphere}
For every metric space $X$, $E_0(X)$ holds if and only if $\LN X=0$.
\end{proposition}
\begin{proof}
If $\LN X=0$, then Theorem~\ref{thm:sphere-main} gives $E_0(X)$.
Suppose that $E_0(X)$ holds with constant $C$ and exponent $a$.
Fix $r>0$ and distinct points $x,y$ in one $r$-chain component.
Put $t=d(x,y)$. The map $f:\{x,y\}\to S^0$ given by $f(x)=-1$ and
$f(y)=1$ has Lipschitz constant $2/t$. By $E_0(X)$, it extends to
$F:X\to S^0$ with $\Lip(F)\le C(2/t)L(2/t)^a$.
For any $r$-chain $x=x_0,\ldots,x_k=y$, there is $j\in\{1,\ldots,k\}$ with
$F(x_{j-1})\ne F(x_j)$, and hence
\[
 \begin{aligned}
 2&=|F(x_j)-F(x_{j-1})|
 \le C(2/t)L(2/t)^a d(x_{j-1},x_j)
 \le C(2/t)L(2/t)^a r,\\
 Q_a(t)&\le tL(t)^{-a}\le C(1+\log2)^a r.
 \end{aligned}
\]
Here $L(2/t)\le(1+\log2)L(t)$. By Lemma~\ref{lem:calculus},
$d(x,y)\le Q_a^{-1}(C(1+\log2)^a r)\le C'rL(r)^a$ uniformly in
$x,y,r$. Taking the supremum gives $\Delta_X(r)\le C'rL(r)^a$,
so $\LN X=0$ by Lemma~\ref{lem:chain}.
\end{proof}

\begin{remark}\label{rem:expanders}
The space $W$ in \cite[Theorem~1.1]{FukanoExpanders} has
$\operatorname{asdim}W=\infty$ and can be chosen so that $S^1$ is a
Lipschitz extensor of $W$. Since $S^1$ is a compact connected Lipschitz
neighborhood retract, restricting the extensions in
\cite[Theorem~1.2]{FukanoExpanders} to $W$ gives $E_1(W)$ with exponent zero.

The equality $\operatorname{asdim}W=\infty$ implies $\LN W=\infty$.
Indeed, if $\LN W\le m<\infty$, then for each $r>0$ the observation
after Definition~\ref{def:nagata} with $s=3r$ and $t=r$ gives a cover
of $W$ with finite mesh, multiplicity at most $m+1$, and Lebesgue radius $r$.
Hence $\operatorname{asdim}W\le m$ by
\cite[Definition~2.13]{FukanoExpanders}, a contradiction.

By Lemma~\ref{lem:upward}, $E_n(W)$ holds for every $n\ge1$.
Thus for each such $n$, the hypothesis $\LN X<\infty$ in
Theorem~\ref{thm:sphere-main} cannot be omitted.
\end{remark}

\section{Dimension comparisons}

\begin{definition}[{\cite[Section~1]{OlsonRobinson2010}}]
For $\alpha,\beta\ge0$, the \emph{$(\alpha,\beta)$-Assouad dimension}
is
\[
 d_A^{\alpha,\beta}(X)=
 \inf\{s\ge0\mid \exists M\ge1,\ X
       \text{ is }(M,s,\alpha,\beta)\text{-almost homogeneous}\}.
\]
The $(0,0)$-Assouad dimension is called the \emph{Assouad dimension}.
\end{definition}

\begin{lemma}\label{lem:annular}
Let $0<t\le R/4$, let $m\ge1$ be an integer, and let $N,K\ge1$.
Suppose that every ball $B(x,R)$ in a metric space $X$ can be covered
by at most $N$ balls of radius $t$, and that every $R/4$-separated
subset of every ball $B(x,2R)$ has cardinality at most $K$.
If
\begin{equation}\label{eq:annularcriterion}
 N K^{m-1}\left(\frac{16t}{R}\right)^m<1,
\end{equation}
then $X$ admits a cover $\mathcal U=\bigcup_{j=1}^m\mathcal U_j$ satisfying
\[
 \mesh\mathcal U\le2R,\qquad
 \dist(U,V)\ge t\quad(U\ne V,\ U,V\in\mathcal U_j).
\]
\end{lemma}

\begin{proof}
We adapt the argument of Le Donne and Rajala
\cite[Section~5]{LeDonneRajala2015}.
We construct one color class at a time. Let $S\subset X$ satisfy
\(N_X(S\cap B(x,R),t)\le H\qquad(x\in X)\)
for some $H\ge0$. If $S=\varnothing$, take $S'=\varnothing$ and use an
empty color class. Otherwise, well-order a maximal $R/4$-separated
subset $\{x_j\mid j\in J\}$ of $S$. By maximality,
$S\subset\bigcup_{j\in J}B(x_j,R/4)$. Put $q=\lfloor R/(2t)\rfloor$.
Since $R/(2t)\ge2$, we have $q\ge R/(4t)$.
For $j\in J$ and integers $0\le i<q$, put
\(A_{j,i}=\{z\in S\mid R-(i+1)t\le d(x_j,z)<R-it\}.\)
For each $j\in J$, choose a cover $\mathcal B_j$ of
$S\cap B(x_j,R)$ by $t$-balls with $\#\mathcal B_j\le H$.
If $B_X(c,t)\in\mathcal B_j$ meets $A_{j,i}$ at $z$, then
$|d(x_j,z)-d(x_j,c)|<t$. The defining inequalities for $A_{j,i}$ give
\[
 \frac{R-d(x_j,c)}{t}-2<i<\frac{R-d(x_j,c)}{t}+1.
\]
The interval has length three, so each ball meets at most four
annuli. Summing over the balls gives
\[
 \sum_{i=0}^{q-1}\#\{B\in\mathcal B_j\mid B\cap A_{j,i}\ne\varnothing\}
 \le4\#\mathcal B_j\le4H.
\]
For each $j$, choose $i_j$ minimizing the summand. The balls counted
at $i_j$ cover $A_{j,i_j}$, so
$N_X(A_{j,i_j},t)\le4H/q\le(16t/R)H$.
Set
\[
 \begin{gathered}
 b_j=R-(i_j+1)t,\quad a_j=b_j+t,\quad R/2\le b_j<a_j\le R,\\
 S'=\bigcup_jA_{j,i_j},\qquad
 Y_j=(S\cap B(x_j,b_j))\setminus
       \left(S'\cup\bigcup_{\nu<j}B(x_\nu,a_\nu)\right).
 \end{gathered}
\]
For $z\in S\setminus S'$, choose the least $j\in J$ for which
$z\in B(x_j,a_j)$. Such an index exists since $a_j>R/2$ for
each $j$ and the balls of radius $R/4$ cover $S$. As
$z\notin A_{j,i_j}$, we have $d(z,x_j)<b_j$. The minimality of
$j$ gives $z\in Y_j$. Thus $S=S'\cup\bigcup_{j\in J}Y_j$ and
$\diam Y_j\le2b_j\le2R$.
If $\nu<j$, $y\in Y_\nu$, and $z\in Y_j$, then $d(x_\nu,y)<b_\nu$
and $d(x_\nu,z)\ge a_\nu$. Hence $d(y,z)>a_\nu-b_\nu=t$,
so $\dist(Y_\nu,Y_j)\ge t$.

To estimate the residual set, fix $x\in X$ and put
$J_x=\{j\in J\mid A_{j,i_j}\cap B(x,R)\ne\varnothing\}$.
For $j\in J_x$, choose $z\in A_{j,i_j}\cap B(x,R)$. Then
$d(x_j,x)\le d(x_j,z)+d(z,x)<2R$. Thus
$\{x_j\mid j\in J_x\}$ is an $R/4$-separated subset of $B(x,2R)$,
so $\#J_x\le K$ by hypothesis. Consequently
\[
 N_X(S'\cap B(x,R),t)
 \le\sum_{j\in J_x}N_X(A_{j,i_j},t)
 \le\#J_x\,\frac{16t}{R}H
 \le\frac{16Kt}{R}H.
\]

Set $S_0=X$ and $H_k=N(16Kt/R)^k$ for $0\le k\le m$.
We construct the sets $S_k$ inductively so that
\[
 N_X(S_k\cap B(x,R),t)\le H_k
 \qquad(x\in X,\ 0\le k\le m).
\]
The case $k=0$ is the covering hypothesis.
For $0\le k<m$, apply the construction with $S=S_k$ and $H=H_k$.
Put $S_{k+1}=S'$ and $\mathcal U_{k+1}=(Y_j)_{j\in J}$, taking both
to be empty if $S_k=\varnothing$. The estimate for $S'$ proves the
induction step since $(16Kt/R)H_k=H_{k+1}$.
We have $S_k=S_{k+1}\cup\bigcup\mathcal U_{k+1}$.
The members of $\mathcal U_{k+1}$ have diameter at most $2R$
and pairwise distances at least $t$.

If $S_{m-1}\ne\varnothing$, each annulus selected in the last step satisfies
\[
 N_X(A_{j,i_j},t)\le\frac{16t}{R}H_{m-1}
 =NK^{m-1}\left(\frac{16t}{R}\right)^m<1
\]
by \eqref{eq:annularcriterion}. Thus all these annuli are empty,
so $S_m=\varnothing$. This also holds if $S_{m-1}=\varnothing$.
It follows that $X=\bigcup_{j=1}^m\bigcup\mathcal U_j$.
\end{proof}

\begin{theorem}\label{thm:almost-assouad-nagata}
Let $\alpha,\beta,s\ge0$ and $M\ge1$, and suppose that
$X$ is $(M,s,\alpha,\beta)$-almost homogeneous.
For every integer $m>s$ and every
\(A\ge\frac{m(\alpha+\beta)}{m-s},\)
$X$ has logarithmic Nagata control in dimension $m-1$ with exponent $A$
and constant $C=C(M,s,\alpha,\beta,m,A)$.
In particular,
\[
 \topdim X\le\LN X\le\lfloor d_A^{\alpha,\beta}(X)\rfloor
\]
whenever $d_A^{\alpha,\beta}(X)<\infty$.
\end{theorem}
\begin{proof}
Fix $m$ and $A$ as above. For $r>0$ set $t=2r$ and $R=QtL(t)^A$,
where $Q\ge8$ will be chosen independently of $r$. Then $t\le R/4$.
For $u\in\{R,2R,R/16\}$ we have
\[
 L(u)\le L(t)+\log Q+A\log L(t)+\log16\le B_Q L(t),
 \qquad B_Q=1+A+\log Q+\log16.
\]
Applying \eqref{eq:AH} at the pairs of radii $(R,t)$ and $(2R,R/16)$ gives
\[
 \begin{aligned}
 N_X(B(x,R),t)&\le M B_Q^\alpha L(t)^{\alpha+\beta}(R/t)^s=:N,\\
 N_X(B(x,2R),R/16)&\le M32^s B_Q^{\alpha+\beta}L(t)^{\alpha+\beta}=:K.
 \end{aligned}
\]
Each $R/16$-ball has diameter at most $R/8$, so it contains at most
one point of an $R/4$-separated set. Hence any such subset of
$B(x,2R)$ has at most $K$ points.

Since $B_Q^\alpha\le B_Q^{\alpha+\beta}$, substitution gives
\begin{align*}
 NK^{m-1}\left(\frac{16t}{R}\right)^m
 &\le16^mM^m32^{s(m-1)}B_Q^{m(\alpha+\beta)}
        L(t)^{m(\alpha+\beta)}(R/t)^{s-m}\\
 &=16^mM^m32^{s(m-1)}B_Q^{m(\alpha+\beta)}
        Q^{s-m}L(t)^{m(\alpha+\beta)-A(m-s)}.
\end{align*}
The choice of $A$ gives $L(t)^{m(\alpha+\beta)-A(m-s)}\le1$.
As $Q\to\infty$, we have $B_Q=O(\log Q)$, so
$B_Q^{m(\alpha+\beta)}Q^{s-m}\to0$ because $s<m$.
Fix $Q\ge8$ so that
$16^mM^m32^{s(m-1)}B_Q^{m(\alpha+\beta)}Q^{s-m}<1$.
Then \eqref{eq:annularcriterion} holds for all $r>0$.
By Lemma~\ref{lem:annular}, $X$ has an $m$-colored cover of mesh at most $2R$
with $\dist(U,V)\ge t=2r>r$ for distinct members of the same color. Moreover,
\(2R=4QrL(2r)^A \le4Q(1+\log2)^A rL(r)^A.\) Thus $C=4Q(1+\log2)^A$ is independent of $r$.

Now suppose $d_A^{\alpha,\beta}(X)<\infty$ and put
$m=\lfloor d_A^{\alpha,\beta}(X)\rfloor+1$. By the definition of
the infimum there are $s<m$ and $M\ge1$ for which \eqref{eq:AH} holds.
The first assertion, with $A=m(\alpha+\beta)/(m-s)$, gives
$\LN X\le m-1=\lfloor d_A^{\alpha,\beta}(X)\rfloor$.
The topological lower bound follows from
Proposition~\ref{prop:topological-bound}.
\end{proof}

\begin{proposition}[{\cite[Corollary~1.8.3]{Engelking1978} and \cite[Section~2]{LangSchlichenmaier2005}}]\label{prop:euclidean-dimensions}
For every integer $d\ge1$, with the Euclidean or the supremum metric,
\(\topdim[0,1]^d=\DN[0,1]^d=\DN\R^d=d.\)
\end{proposition}

\begin{lemma}\label{lem:dense-approx}
Let $D$ and $X$ be metric spaces. For each $j\ge1$, let
$\varnothing\ne F_j\subset D$, $b_j>0$, and $\iota_j:F_j\to X$.
Suppose that
\[
 \sup_{x\in D}d_D(x,F_j)\longrightarrow0\quad(j\to\infty),\qquad
 d_X(\iota_j u,\iota_j v)=b_jd_D(u,v)\quad(j\ge1,\ u,v\in F_j).
\]
Then $\DN D\le\DN X$.
\end{lemma}
\begin{proof}
Suppose $\DN X=n<\infty$ with linear control constant $C$.
For $r>0$ choose $j$ with $\sup_{x\in D}d_D(x,F_j)<r/4$.
Take an $(n+1)$-colored $2b_jr$-separated cover of $X$ of mesh at most
$2Cb_jr$. Taking nonempty preimages under $\iota_j$ gives an
$(n+1)$-colored $2r$-separated cover of $F_j$ of mesh at most $2Cr$.
The open $r/4$-neighborhoods of these sets in $D$ cover $D$ by the
choice of $j$. They have diameter at most $(2C+1/2)r$, and distinct
members of the same color are at distance greater than $2r-2(r/4)=3r/2>r$.
\end{proof}
\begin{theorem}\label{thm:counterexample}
There exists a countable compact metric space $X$ with
$N(X,r)\le 1+\log^+(1/r)$ for all $r>0$.
It is $(1,0,0,1)$-almost homogeneous and satisfies
$d_A^{0,1}(X)=\LN X=0$ and $\DN X=\infty$.
The space $X$ has one-color control with every exponent
$\varepsilon>0$. For $\varepsilon=1$ one may take $C_1=4$.
\end{theorem}

\begin{proof}
For $k\ge1$, put
\[
 Q_k=\{0,1,\ldots,k\}^k,\qquad
 S_k=\sum_{i=1}^k(i+1)^i,\qquad b_k=\exp(-S_k).
\]
Put $Q_0=\{o\}$, $b_0=0$, and $X=\bigsqcup_{k\ge0}Q_k$. Define
\[
 d(x,y)=
 \begin{cases}
 (b_k/k)\|x-y\|_\infty,&x,y\in Q_k,\ k\ge1,\\
 b_i+b_j,&x\in Q_i,\ y\in Q_j,\ i\ne j,\\
 0,&x=y=o.
 \end{cases}
\]
$d$ is a metric on $X$. Indeed, for $k\ge1$ the restriction
of $d$ to $Q_k$ is $b_k/k$ times the supremum metric.
If two vertices of a triangle lie in $Q_i$ and the third in $Q_j$ with
$i\ne j$, two sides have length $b_i+b_j$ and the third has length at most $b_i$.
For $x\in Q_i$, $y\in Q_j$, and $z\in Q_k$ with $i,j,k$ pairwise distinct,
$d(x,z)=b_i+b_k\le b_i+2b_j+b_k=d(x,y)+d(y,z)$.

Since each $Q_k$ is finite, $X$ is countable. As $k\to\infty$,
$d(o,x)=b_k\to0$ uniformly for $x\in Q_k$. Thus every neighborhood
of $o$ contains all but finitely many points of $X$, so $X$ is compact.

For $0<r\le b_1$, choose $k$ with $b_{k+1}<r\le b_k$.
The ball $B_X(o,r)$ contains all $Q_i$ with $i>k$.
Centering an $r$-ball at each of the remaining $S_k$ points gives
$N(X,r)\le S_k+1\le1+\log(1/r)$. For $r>b_1$, $X=B_X(o,r)$.
Thus $N_X(B_X(x,R),r)\le N(X,r)\le L(r)$ for $x\in X$ and $0<r<R$,
so $d_A^{0,1}(X)=0$.

Suppose $\DN X=n<\infty$ and set $m=n+1$.
Equip $[0,1]^m$ with the supremum metric $d_\infty$.
For each $k\ge m$, put $H_k=\{0,1/k,\ldots,1\}^m$ and define
\[
 \iota_k:H_k\to Q_k,\qquad
 \iota_k(t)=(kt_1,\ldots,kt_m,\underbrace{0,\ldots,0}_{k-m}).
\]
Then $d(\iota_k(t),\iota_k(t'))=b_kd_\infty(t,t')$ for $t,t'\in H_k$.
Rounding each coordinate down to a multiple of $1/k$ gives
$\sup_{t\in[0,1]^m}d_\infty(t,H_k)\le1/k\to0$ as $k\to\infty$.
Thus Lemma~\ref{lem:dense-approx} and Proposition~\ref{prop:euclidean-dimensions}
give $m=\DN[0,1]^m\le\DN X=n$, a contradiction.

Fix $\varepsilon>0$ and put $A_\varepsilon=\sup_{k\ge1} k/S_k^\varepsilon$
and $C_\varepsilon=\max\{4,2A_\varepsilon\}$.
Since $S_k\ge(k+1)^k$, we have $k/S_k^\varepsilon\to0$ as
$k\to\infty$. Thus $A_\varepsilon<\infty$ and $A_1\le1$.
For $r>0$, cover $X$ by its $2r$-chain components. Since
$\dist(Q_k,X\setminus Q_k)=b_k=d(o,x)$ for $x\in Q_k$, $k\ge1$,
the component of $o$ is $\{o\}\cup\bigcup_{b_k\le2r}Q_k$
and has diameter at most $4r$.
Fix $k$ with $b_k>2r$. If $b_k/k>2r$, each point of $Q_k$ forms a singleton
component. Suppose $b_k/k\le2r$. Then unit coordinate steps connect all
points of $Q_k$ by $2r$-chains. Since $b_k>2r$, we have
$\log(1/r)>S_k+\log2$ and
\[
 \diam Q_k=b_k\le2kr\le2A_\varepsilon rS_k^\varepsilon
                   \le C_\varepsilon rL(r)^\varepsilon.
\]
Distinct components are at distance at least $2r>r$.
Thus $X$ has one-color control with exponent $\varepsilon$ and
constant $C_\varepsilon$, with $C_1=4$.
\end{proof}

\section{Applications to Mandelbrot percolation}

\subsection{Null permeability}

A curve in $\R^d$ is a continuous map $\gamma:[0,1]\to\R^d$.
It is rectifiable if its length
\[
 \len(\gamma)=\sup_{0=t_0<\cdots<t_k=1}
                    \sum_{i=1}^k|\gamma(t_i)-\gamma(t_{i-1})|
\]
is finite.
A Jordan curve $C$ is the image of a continuous injection $f:S^1\to\R^2$.
The length of $C$ is that of the curve
$t\mapsto f(\cos(2\pi t),\sin(2\pi t))$, $0\le t\le1$.
The closed Jordan domain bounded by $C$ is the union of $C$ and the
bounded component of $\R^2\setminus C$.
We write $[x,y]$ for the closed segment from $x$ to $y$.
\begin{definition}[{\cite[Definition~1.2]{LRST}}]\label{def:null}
A set $K\subset\R^d$ is \emph{null permeable} if, for every
$x,y\in\R^d$ and $\varepsilon>0$, there is a rectifiable curve
$\gamma$ from $x$ to $y$ such that
$\len(\gamma)\le |x-y|+\varepsilon$ and
$\gamma([0,1])\cap K\subset\{x,y\}$.
\end{definition}

For a subset $K$ of a Euclidean affine subspace $E$ and $r>0$,
write $K_r^E=\{z\in E\mid \dist(z,K)\le r\}$ for its
\emph{closed tubular neighborhood in $E$}. When $E=\R^d$, write $K_r$.
We use $\vol^m$ for Lebesgue measure on an $m$-dimensional Euclidean
affine subspace, identified isometrically with $\R^m$.
We write $\operatorname{conv}A$ for the convex hull of $A\subset\R^d$.

In the planar case, write $D_r=\Delta_K(6r)+6r$ for compact
$K\subset\R^2$ and $r>0$.

\Needspace{9\baselineskip}
\begin{lemma}\label{lem:obstacles}
Let $\varnothing\ne K\subset\R^2$ be compact and $r>0$. There exist
$m\ge1$ and pairwise disjoint closed Jordan domains $H_1,\ldots,H_m$
with rectifiable boundaries such that
\[
 \begin{gathered}
 K_r\subset\bigcup_{i=1}^m\operatorname{int}H_i,\\
 H_i\cap K\ne\varnothing,\qquad
 \diam H_i\le D_r,\qquad \partial H_i\cap K_r=\varnothing
 \quad(1\le i\le m),\\
 \sum_{i=1}^m\len(\partial H_i)
 \le \frac{24}{r}\vol^2(K_r).
 \end{gathered}
\]
\end{lemma}
\begin{proof}
By compactness, choose a maximal finite set $\{a_1,\ldots,a_N\}\subset K$
with $|a_i-a_j|>r$ for $i\ne j$. The closed $r$-disks about the $a_j$
cover $K$ by maximality. The disks $B(a_j,r/2)$ are pairwise disjoint
and contained in $K_r$, so $N\pi(r/2)^2\le\vol^2(K_r)$.
Choose $\rho\in(2r,3r)$ unequal to any $|a_i-a_j|/2$ or to the
circumradius of any noncollinear triple of centers.
Then no two of the circles $\partial B(a_i,\rho)$ are tangent,
and no three have a common point. Set
\(U=\bigcup_{j=1}^N\overline B(a_j,\rho).\)
By compactness, each point of $K_r$ is within $r$ of a point of $K$,
hence within $2r<\rho$ of some $a_j$.

Fix a connected component $V$ of $U$. If $\overline B(a_i,\rho)$ meets $V$,
then $\overline B(a_i,\rho)\subset V$ by connectedness of the disk. Define
\[
 I_V=\{j\in\{1,\ldots,N\}\mid\overline B(a_j,\rho)\subset V\},\qquad
 E_V=\{\{i,j\}\mid i,j\in I_V,\ i<j,\ |a_i-a_j|<2\rho\}.
\]
Two distinct closed disks in $V$ meet exactly when their indices
form an edge, since tangencies were excluded. If $(I_V,E_V)$ were
disconnected, the unions of the disks in its components would partition
$V$ into finitely many disjoint nonempty compact sets. Thus the graph
is connected.
For each edge $\{i,j\}$, the open disks $B(a_i,\rho)$ and $B(a_j,\rho)$
intersect. Hence $O=\bigcup_{i\in I_V}B(a_i,\rho)$ is connected.
Since $O\subset\operatorname{int}V\subset\overline O=V$, the interior
of $V$ is connected and $V=\overline{\operatorname{int}V}$.

For $i\in I_V$, call a point of $\partial B(a_i,\rho)$ \emph{exposed}
if it lies outside $O$. Every point of $\partial V$ lies on a circle
and is exposed. Conversely, near an exposed point on just one circle,
$V$ coincides with the corresponding closed disk. At an exposed
intersection, the two circles cross transversely, leaving a sector
outside both disks. No third disk contains the point. In either case
the point lies on $\partial V$.
Thus $\partial V$ consists of exposed circular arcs and possibly
entire circles. At a point of $\partial V$ where two circles meet,
exactly one arc from each circle is exposed near the crossing.
The exposed arcs with endpoints form a finite graph embedded in the
plane, with the crossings on $\partial V$ as vertices. Two arcs may
have the same endpoints. Each vertex has degree two, so each connected
component is a Jordan curve. Together with any entire exposed circles,
these curves express $\partial V$ as a finite disjoint union of
piecewise circular Jordan curves.

Choose a unit vector $e$ for which the numbers $e\cdot a_i$,
$i\in I_V$, are distinct. If $i$ maximizes $e\cdot a_i$ over $I_V$,
then $x_*=a_i+\rho e$ uniquely maximizes $e\cdot x$ over $V$ and belongs
to no other disk. Let $\Gamma$ be the boundary curve through $x_*$
and $G$ the bounded component of $\R^2\setminus\Gamma$.
Choose an open disk $B$ centered at $x_*$ of radius less than $\rho$
that misses the other closed disks. Then $B\cap V=B\cap\overline B(a_i,\rho)$,
and the arc $B\cap\Gamma$ divides $B$ into
two components. Since $x_*$ lies on the boundary of each component of
$\R^2\setminus\Gamma$ by the Jordan curve theorem, one component of
$B\setminus\Gamma$ lies in $G$ and the other in the exterior of $\Gamma$.
The ray $x_*+te$, $t>0$, avoids $V$, so the component of
$B\setminus\Gamma$ meeting this ray lies in the unbounded component
of $\R^2\setminus\Gamma$. Hence $B\cap\operatorname{int}V\subset G$.
Since $\operatorname{int}V$ is connected and disjoint from $\Gamma$,
we have $\operatorname{int}V\subset G$. Taking closures gives
$\Gamma\subset V\subset H_V$, where $H_V=\overline G$.

For distinct components $V,W$ of $U$, the Jordan curves
$\partial H_V\subset V$ and $\partial H_W\subset W$ are disjoint.
Each curve lies in one complementary component of the other.
By the Jordan curve theorem, either the closed domains are disjoint
or one lies in the interior of the other.
The maximal members $H_1,\ldots,H_m$ of the finite family
$\{H_V\mid V\text{ is a component of }U\}$ are therefore pairwise disjoint.
For each $V$, choose $j$ with $H_V\subset H_j$.
Then $B(a_i,\rho)\subset\operatorname{int}H_j$ for every $i\in I_V$.

For $i,j\in I_V$, the centers along a path from $i$ to $j$ in
$(I_V,E_V)$ form a $6r$-chain in $K$, since consecutive centers
are less than $2\rho<6r$ apart. Therefore
\[
 |a_i-a_j|\le\Delta_K(6r),\qquad
 |z-z'|\le2\rho+\Delta_K(6r)<D_r
 \quad
 \left(z\in\overline B(a_i,\rho),\ z'\in\overline B(a_j,\rho)\right).
\]
In particular, $\diam V\le D_r$. The convex set
\[
 C_V:=\operatorname{conv}V
 =\left\{\sum_{i\in I_V}\lambda_i a_i+b\ \middle|\
 \lambda_i\ge0,\ \sum_{i\in I_V}\lambda_i=1,\ b\in\R^2,\ |b|\le\rho\right\}
\]
is compact. For $z\notin C_V$, let $y$ be the nearest point of $C_V$
to $z$. The ray $z+t(z-y)$, $t\ge0$, misses $C_V$ since
$\langle z-y,w-y\rangle\le0$ for all $w\in C_V$. Since
$\partial H_V\subset V\subset C_V$, the ray avoids $\partial H_V$,
so $z$ lies outside $H_V$. Thus $H_V\subset C_V$.
For every $y\in V$, convexity gives $C_V\subset\overline B(y,\diam V)$.
Hence $V\subset\overline B(x,\diam V)$ for every $x\in C_V$.
Taking convex hulls again gives $\diam H_V\le\diam C_V\le\diam V\le D_r$.
Also $H_V\cap K\supset\{a_i\mid i\in I_V\}\ne\varnothing$.
The disks $B(a_j,\rho)$ cover $K_r$ and lie in
$\bigcup_i\operatorname{int}H_i$. Since the $H_i$ are disjoint,
$\partial H_i\cap K_r=\varnothing$ for every $i$.
The boundary arcs on each circle $\partial B(a_j,\rho)$ meet only at
endpoints, so their total length on that circle is at most $2\pi\rho$.
Using $\rho<3r$ and the bound on $N$, we obtain
\[
 \sum_{i=1}^m\len(\partial H_i)
 \le\sum_{j=1}^N2\pi\rho
 \le6\pi rN\le\frac{24}{r}\vol^2(K_r).
\]
\end{proof}

\begin{lemma}\label{lem:detour}
Let $\varnothing\ne K\subset\R^2$ be compact, let $x,y\in\R^2\setminus K$
be distinct, and set $\delta=\min\{\dist(x,K),\dist(y,K)\}$.
If $0<\eta<\delta/4$ and $r>0$ satisfies $D_r<\delta/2$, then
there is a rectifiable curve $\gamma$ in $\R^2\setminus K_r$ from
$x$ to $y$ with
\[
 \len(\gamma)\le |x-y|+2\eta+\frac{12}{\eta}\frac{D_r}{r}\vol^2(K_r).
\]
\end{lemma}
\begin{proof}
Let $v$ be a unit vector perpendicular to $y-x$. For the domains from
Lemma~\ref{lem:obstacles}, set
\[
 J_i=\{\langle z-x,v\rangle\mid z\in H_i\},\qquad
 L_t=x+tv+\R(y-x),\qquad
 S(t)=\sum_{i=1}^m\mathbf1_{J_i}(t)\len(\partial H_i).
\]
Here $\mathbf1_A$ denotes the indicator of $A$.
Since $L_t$ is the level set at $t$ of the $1$-Lipschitz map
$z\mapsto\langle z-x,v\rangle$, it meets $H_i$ exactly when $t\in J_i$.
Each $J_i$ is a compact interval with $\vol^1(J_i)\le\diam H_i\le D_r$
because $H_i$ is compact and connected.
Integrating and applying Lemma~\ref{lem:obstacles} gives
\[
 \int_{\R}S(t)\,dt
 =\sum_{i=1}^m\vol^1(J_i)\len(\partial H_i)
 \le24\frac{D_r}{r}\vol^2(K_r).
\]
Since $S\ge0$, averaging over $(-\eta,\eta)$ gives some $t$ in this interval with
\[
 S(t)\le\frac1{2\eta}\int_{-\eta}^{\eta}S(s)\,ds
 \le\frac{12}{\eta}\frac{D_r}{r}\vol^2(K_r).
\]

The points $x+tv$ and $y+tv$ lie outside $\bigcup_i H_i$.
Indeed, fix $i$ and choose $k_i\in H_i\cap K$. For
$u\in\{x,y\}$ and $z\in H_i$ we have
\[
 |u+tv-z|\ge |u-k_i|-|t|-|z-k_i|\ge\delta-|t|-D_r>\delta/4.
\]

Write $\ell(s)=x+tv+s(y-x)$ for $0\le s\le1$.
Set $b_0=0$ and $R_0=\{1,\ldots,m\}$. At step $j\ge1$, stop if
$\ell([b_{j-1},1])$ is disjoint from $\bigcup_{i\in R_{j-1}}H_i$.
Otherwise define
\[
 \begin{aligned}
 a_j&=\min\{s\in[b_{j-1},1]\mid
                  \ell(s)\in\bigcup_{i\in R_{j-1}}H_i\},
       &\ell(a_j)&\in H_{i_j},\\
 b_j&=\max\{s\in[a_j,1]\mid \ell(s)\in H_{i_j}\},
       &R_j&=R_{j-1}\setminus\{i_j\}.
 \end{aligned}
\]
The sets of parameters defining $a_j$ and $b_j$ are nonempty and
compact by the stopping rule and continuity of $\ell$. Disjointness of
the $H_i$ determines $i_j$ uniquely. We have $b_{j-1}<a_j$ since
$\ell(b_{j-1})$ equals $x+tv$ for $j=1$ and belongs to $H_{i_{j-1}}$
for $j>1$. Also $b_j<1$ since $\ell(1)=y+tv\notin H_{i_j}$.
By continuity of $\ell$ and the extremal properties of $a_j$ and $b_j$,
$\ell(a_j),\ell(b_j)\in\partial H_{i_j}$.

If $a_j<b_j$, replace the restriction $\ell|_{[a_j,b_j]}$ by
a subarc of $\partial H_{i_j}$ joining $\ell(a_j)$ to $\ell(b_j)$,
parametrized on $[a_j,b_j]$. Its length is at most $\len(\partial H_{i_j})$.
If $a_j=b_j$, leave the point $\ell(a_j)$ unchanged.
Continue along the original segment $\ell|_{[b_j,1]}$.
Each step removes one index, so the procedure stops after at most $m$ steps.
For each step $j$, $\ell([b_{j-1},a_j))$ misses all domains
indexed by $R_{j-1}$. For any earlier step $s<j$,
$\ell((b_s,1])\cap H_{i_s}=\varnothing$ by the definition of $b_s$.
At termination, the final segment also misses every remaining domain
by the stopping rule. Thus the retained segments avoid every
$\operatorname{int}H_i$. Each inserted arc lies on $\partial H_{i_j}$
and is disjoint from all $H_i$ with $i\ne i_j$.
Since $K_r\subset\bigcup_i\operatorname{int}H_i$, the concatenated curve
$\widetilde\gamma$ avoids $K_r$. Its retained segments have total length
at most $|x-y|$, and each boundary contributes at most once. Hence
\[
 \len(\widetilde\gamma)
 \le |x-y|+\sum_{i\mid L_t\cap H_i\ne\varnothing}\len(\partial H_i)
 =|x-y|+S(t).
\]

Since $r\le D_r/6<\delta/12$, for $u\in\{x,y\}$ and $0\le s\le1$
we have $\dist(u+stv,K)\ge\delta-|t|>3\delta/4>r$.
Concatenating $[x,x+tv]$, $\widetilde\gamma$, and $[y+tv,y]$ gives
a curve $\gamma$ in $\R^2\setminus K_r$. The bound on $S(t)$ and
$\len(\gamma)\le2|t|+|x-y|+S(t)$ give the required estimate.
\end{proof}

\begin{lemma}[{\cite[Lemma~1.5]{LRST}}]\label{lem:exterior-endpoints}
Let $K\subset\R^d$ have empty interior. Suppose that, for every
$x,y\in\R^d\setminus K$ and $\varepsilon>0$, there is a rectifiable
curve in $\R^d\setminus K$ from $x$ to $y$ of length less than
$|x-y|+\varepsilon$. Then $K$ is null permeable.
\end{lemma}
\begin{proposition}\label{prop:plane-removal}
A compact set $K\subset\R^2$ is null permeable if
\begin{equation}\label{eq:general-condition}
 \liminf_{r\downarrow0}
 \frac{\Delta_K(6r)+6r}{r}\vol^2(K_r)=0.
\end{equation}
Suppose $C,A,r_0>0$, $a\ge0$, and $s<2$ satisfy
\begin{equation}\label{eq:log-area}
 \Delta_K(r)\le CrL(r)^a,\qquad
 \vol^2(K_r)\le Ar^{2-s}\qquad(0<r<r_0).
\end{equation}
Then for each $x,y\in\R^2\setminus K$ there are $r_1,B>0$ such that,
for every $0<r<r_1$, a rectifiable curve $\gamma_r$ in
$\R^2\setminus K_r$ joins $x$ to $y$ with
$\len(\gamma_r)\le |x-y|+B r^{(2-s)/2}L(r)^{a/2}$.
\end{proposition}
\begin{proof}
The line segment suffices if $K=\varnothing$. Otherwise put
$Q(r)=(D_r/r)\vol^2(K_r)$.
For any two points in the same $6r$-chain component, choose a
$6r$-chain $x_0,\ldots,x_n$ between them with the fewest steps.
Nonconsecutive vertices are more than $6r$ apart, since otherwise
we could shorten the chain. The open $r$-disks centered at the
even-indexed vertices are thus pairwise disjoint and contained in $K_r$.
There are at least $(n+1)/2$ such disks.
Hence
\[
 |x_0-x_n|+6r\le 6r(n+1)\le \frac{12}{\pi r}\vol^2(K_r).
\]
Taking the supremum first over pairs in each $6r$-chain component
and then over the components gives $D_r\le12\vol^2(K_r)/(\pi r)$,
so $D_r^2\le(12/\pi)Q(r)$.

Fix distinct $x,y\notin K$ and let $\delta=\min\{\dist(x,K),\dist(y,K)\}$.
Since $K\ne\varnothing$, $Q(r)>0$ for $r>0$. Whenever
$\sqrt{Q(r)}<\delta/4$, we have $D_r\le\sqrt{12/\pi}\sqrt{Q(r)}<\delta/2$.
With $\eta=\sqrt{Q(r)}$, Lemma~\ref{lem:detour} gives a curve in
$\R^2\setminus K_r$ from $x$ to $y$ of length at most
$|x-y|+2\eta+12Q(r)/\eta=|x-y|+14\sqrt{Q(r)}$.
Under \eqref{eq:general-condition}, $\liminf_{r\downarrow0}Q(r)=0$.
Since $6\vol^2(K)\le Q(r)$ for every $r>0$, we have $\vol^2(K)=0$,
so $K$ has empty interior. For every $\varepsilon>0$ we can choose
$r>0$ with $\sqrt{Q(r)}<\min\{\delta/4,\varepsilon/14\}$.
The resulting curve avoids $K$ and has length less than
$|x-y|+\varepsilon$. Lemma~\ref{lem:exterior-endpoints} now applies.

For $0<r<r_0/6$, \eqref{eq:log-area} and
$L(6r)\le(1+\log6)L(r)$ give
\[
 Q(r)\le A\bigl(6C(1+\log6)^a+6\bigr)r^{2-s}L(r)^a
 \longrightarrow0\qquad(r\downarrow0).
\]
Thus $\sqrt{Q(r)}<\delta/4$ for all sufficiently small $r>0$.
For $x\ne y$ the length bound follows with
$B=14\sqrt{A(6C(1+\log6)^a+6)}$. If $x=y\notin K$, use the
constant curve for $r<\dist(x,K)$.
\end{proof}

\begin{theorem}\label{thm:main-removal}
Let $K\subset\R^d$ be compact, where $d\ge2$. If
\begin{equation}\label{eq:general-removal}
 \liminf_{r\downarrow0}
 \frac{\Delta_K(6r)+6r}{r}\vol^d(K_r)=0,
\end{equation}
then $K$ is null permeable.
\end{theorem}
\begin{proof}
For $K=\varnothing$ use line segments, and for $d=2$ apply
Proposition~\ref{prop:plane-removal}. Suppose $d>2$ and $K\ne\varnothing$.
By \eqref{eq:general-removal}, choose a sequence $(r_j)$ such that
$r_j\downarrow0$ as $j\to\infty$ and
\[
 w_j=\frac{\Delta_K(6r_j)+6r_j}{r_j},\qquad
 w_j\vol^d(K_{r_j})\longrightarrow0\qquad(j\to\infty).
\]
Since $6\vol^d(K)\le w_j\vol^d(K_{r_j})$, $K$ has empty interior.
Fix distinct $x,y\in\R^d\setminus K$ and $\varepsilon>0$.
By Lemma~\ref{lem:exterior-endpoints}, it suffices to construct a
curve joining $x$ to $y$ in $\R^d\setminus K$ of length less than
$|x-y|+\varepsilon$.

Take a two-dimensional linear subspace $P$ containing $y-x$.
For $z\in P^\perp$ write $P_z=P+z$ and $S_z=K\cap P_z$.
Since $S_z\subset K$, we have $(S_z)_r^{P_z}\subset K_r\cap P_z$ and
$\Delta_{S_z}(6r)\le\Delta_K(6r)$ for all $r>0$.
For each $j$, define $f_j:P^\perp\to[0,\infty)$ by
\[
 f_j(z)=w_j\vol^2(K_{r_j}\cap P_z)
       =w_j\int_P\mathbf1_{K_{r_j}}(u+z)\,d\vol^2(u).
\]
By Tonelli's theorem, $f_j$ is measurable and
$\int_{P^\perp} f_j\,d\vol^{d-2}=w_j\vol^d(K_{r_j})$.
Fatou's lemma gives
\[
 0\le\int_{P^\perp}\liminf_{j\to\infty}f_j(z)\,d\vol^{d-2}(z)
 \le\liminf_{j\to\infty}w_j\vol^d(K_{r_j})=0.
\]
Hence $\liminf_{j\to\infty}f_j(z)=0$ for almost every $z\in P^\perp$.
For each such $z$,
\[
 \begin{aligned}
 0&\le\liminf_{r\downarrow0}
   \frac{\Delta_{S_z}(6r)+6r}{r}\vol^2((S_z)_r^{P_z})\\
 &\le\liminf_{j\to\infty}
   \frac{\Delta_{S_z}(6r_j)+6r_j}{r_j}\vol^2((S_z)_{r_j}^{P_z})
 \le\liminf_{j\to\infty} f_j(z)=0.
 \end{aligned}
\]
Identifying $P_z$ with $\R^2$ by an isometry, we obtain from
Proposition~\ref{prop:plane-removal} that $S_z$ is null permeable
in $P_z$ for almost every $z\in P^\perp$.

Let $z_0$ be the common projection of $x,y$ onto $P^\perp$ and set
$\delta=\min\{d(x,K),d(y,K)\}>0$. Every open ball in $P^\perp$ has
positive measure, so we can choose such a $z$ with
$|z-z_0|<\nobreak\min\{\delta/2,\varepsilon/4\}$. Put $h=z-z_0$.
Then $x+h,y+h\in P_z$, and both connecting segments $[x,x+h]$
and $[y,y+h]$ stay at distance at least $\delta-|h|>0$ from $K$.

Since $S_z$ is null permeable in $P_z$ and $x+h,y+h\notin S_z$,
there is a curve from $x+h$ to $y+h$ in $P_z\setminus S_z$ of length
at most $|x-y|+\varepsilon/2$. Adjoining $[x,x+h]$ and $[y+h,y]$
gives a curve in $\R^d\setminus K$ from $x$ to $y$ of length at most
$2|h|+|x-y|+\varepsilon/2<|x-y|+\varepsilon$.
By Lemma~\ref{lem:exterior-endpoints}, $K$ is null permeable.
\end{proof}

\begin{definition}[{\cite[Section~3.1]{Falconer2003}}]
For a nonempty totally bounded metric space $X$, the \emph{lower}
and \emph{upper box dimensions} are
\[
 \LBD X=\liminf_{r\downarrow0}\frac{\log N(X,r)}{\log(1/r)},
 \qquad
 \BD X=\limsup_{r\downarrow0}\frac{\log N(X,r)}{\log(1/r)}.
\]
\end{definition}

\begin{corollary}\label{cor:log-removal}
Let $K\subset\R^d$ be compact, $d\ge2$. If for some $C,r_0>0$ and $a\ge0$,
\[
 \Delta_K(r)\le CrL(r)^a\quad(0<r<r_0),\qquad
 \liminf_{r\downarrow0}L(r)^a\vol^d(K_r)=0,
\]
then $K$ is null permeable. In particular, every nonempty compact $K\subset\R^d$
with $\LN K=0$ and $\LBD K<d$ is null permeable.
\end{corollary}
\begin{proof}
For $0<r<r_0/6$,
\[
 \frac{\Delta_K(6r)+6r}{r}
 \le6CL(6r)^a+6
 \le\bigl(6C(1+\log6)^a+6\bigr)L(r)^a.
\]
Multiplying by $\vol^d(K_r)$ and taking the lower limit as
$r\downarrow0$ gives \eqref{eq:general-removal} by hypothesis.
Thus $K$ is null permeable by Theorem~\ref{thm:main-removal}.

Now suppose $K\ne\varnothing$, $\LN K=0$, and $\LBD K<d$.
Choose $\LBD K<s<d$. By Lemma~\ref{lem:chain}, there are $C\ge1$
and $a\ge0$ with $\Delta_K(r)\le CrL(r)^a$ for all $r>0$.
By the definition of $\LBD K$, choose $r_j\in(0,1)$ with
$r_j\downarrow0$ as $j\to\infty$ and $N(K,r_j)<r_j^{-s}$ for every $j$.
Fix $j$ and choose $x_1,\ldots,x_{N(K,r_j)}\in K$
such that $K\subset\bigcup_i B_K(x_i,r_j)$. Then
$K_{r_j}\subset\bigcup_i B_{\R^d}(x_i,2r_j)$. Indeed, by compactness each
$z\in K_{r_j}$ has a nearest point $y\in K$, and for some $i$ we have
$|z-x_i|\le |z-y|+|y-x_i|<2r_j$.
With $\omega_d=\vol^d(B(0,1))$ we obtain
\[
 L(r_j)^a\vol^d(K_{r_j})
 \le \omega_d(2r_j)^d N(K,r_j)L(r_j)^a
 \le 2^d\omega_d r_j^{d-s}L(r_j)^a\longrightarrow0\qquad(j\to\infty).
\]
Thus $\liminf_{r\downarrow0}L(r)^a\vol^d(K_r)=0$, so $K$ is null
permeable by the first assertion. This completes the proof of
Theorem~\ref{main:application}\textup{(i)}.
\end{proof}

\begin{corollary}
Under the hypotheses of Theorem~\ref{thm:main-removal}, let $Y$ be a metric
space and let $f:\R^d\to Y$ be continuous. Suppose that $H\ge0$ and,
for every $z\notin K$, there is $\rho_z>0$ such that
\[
 B(z,\rho_z)\subset\R^d\setminus K,\qquad
 d_Y(f(u),f(v))\le H|u-v|\quad(u,v\in B(z,\rho_z)).
\]
Then $d_Y(f(x),f(y))\le H|x-y|$ for all $x,y\in\R^d$.
In particular, a continuous function $f:\R^d\to\R$ that is $C^1$ on
$\R^d\setminus K$ and satisfies $|\nabla f(z)|\le H$ for every
$z\notin K$ is globally $H$-Lipschitz.
\end{corollary}
\begin{proof}
By Theorem~\ref{thm:main-removal}, $K$ is null permeable.
For $x,y\notin K$ and $\varepsilon>0$, choose a rectifiable curve
$\gamma$ from $x$ to $y$ outside $K$ of length at most
$|x-y|+\varepsilon$. By compactness of $[0,1]$, the open cover
$\{\gamma^{-1}(B(z,\rho_z))\mid z\notin K\}$ has a Lebesgue radius $h>0$.
Choose a partition $0=t_0<\cdots<t_k=1$ of mesh less than $h$.
For each $i$, $[t_{i-1},t_i]\subset B_{[0,1]}(t_{i-1},h)$, so
$\gamma([t_{i-1},t_i])\subset B(z,\rho_z)$ for some $z\notin K$.
The triangle inequality in $Y$ and the local bounds on these balls give
\[
 d_Y(f(x),f(y))\le H\sum_{i=1}^k|\gamma(t_i)-\gamma(t_{i-1})|
 \le H\len(\gamma)\le H(|x-y|+\varepsilon).
\]
Letting $\varepsilon\downarrow0$, we obtain $d_Y(f(x),f(y))\le H|x-y|$
for $x,y\notin K$. Since $(\Delta_K(6r)+6r)/r\ge6$,
\eqref{eq:general-removal} implies $\vol^d(K)=0$.
Thus $\R^d\setminus K$ is dense, and continuity extends the bound to all of $\R^d$.
The final assertion follows from the mean value inequality on balls
contained in $\R^d\setminus K$.
\end{proof}

\subsection{Mandelbrot percolation}

We bound the diameters of the components of the finite approximations
by counting paths of cubes. The resulting chain bound and a first-moment
estimate imply null permeability.

\begin{definition}
Fix integers $d\ge1$ and $M\ge2$, and let $p\in(0,1]$.
Put $H=[0,1]^d$, $h_n=M^{-n}$ and, for $n\ge0$,
\[
 \mathcal Q_n=\{h_n(u+H)\mid u\in\{0,\ldots,M^n-1\}^d\}.
\]
Each $Q\in\mathcal Q_n$ is a closed cube of side length $h_n$.
For $n\ge1$, the parent of $Q\in\mathcal Q_n$ is the unique cube
in $\mathcal Q_{n-1}$ containing $Q$. The depth-$t$ descendants of
$Q\in\mathcal Q_n$ are the cubes in $\mathcal Q_{n+t}$ contained in
$Q$ ($n\ge0$, $t\in\mathbb N$). On a probability space
$(\Omega,\mathcal F,\mathbb P)$, assign independent Bernoulli labels
$\xi_Q$ with $\mathbb P(\xi_Q=1)=p$ to all positive-level cubes,
including those whose parents are discarded.
Define the families $\mathcal R_n$ of retained cubes recursively.
Set $\mathcal R_0=\{H\}$. For $n\ge1$, retain $Q\in\mathcal Q_n$ if
and only if its parent belongs to $\mathcal R_{n-1}$ and $\xi_Q=1$. Put
\[
 E^{(n)}=\bigcup_{Q\in\mathcal R_n}Q,\qquad
 Z_n=\#\mathcal R_n,\qquad
 E=E(M,p)=\bigcap_{n\ge0}E^{(n)}.
\]
The sets $E^{(n)}$ are the finite approximations to \emph{Mandelbrot
percolation} $E$. Let $\mathcal F_0$ be the trivial $\sigma$-algebra
and put $\mathcal F_n=\sigma(\{\xi_Q\mid Q\in\mathcal Q_i,\ 1\le i\le n\})$
for $n\ge1$.
By nested compactness the \emph{survival event} is
$S=\{E\ne\varnothing\}=\bigcap_{n\ge0}\{Z_n>0\}$.
An assertion holds almost surely on $S$ if it holds on $S\setminus N$
for some measurable $N$ with $\mathbb P(N)=0$, even when $\mathbb P(S)=0$.
\end{definition}

Each atom of $\mathcal F_k$ determines $\mathcal R_k$. Conditional on
any such atom of positive probability, the labels at levels greater than $k$
retain their product law. Distinct level-$k$ cubes have disjoint
families of strict descendants, even across a shared face, because
each descendant has a unique level-$k$ ancestor. Their descendant
labels are therefore conditionally independent.

Write $\mathcal C(F)$ for the family of connected components of a compact
set $F$. A set is \emph{totally disconnected} if every component is a
singleton. For $n\ge0$, put
$D_n=\max_{C\in\mathcal C(E^{(n)})}\diam C$, with $\max\varnothing=0$.
Join intersecting cubes in $\mathcal R_n$ by edges. For each connected
component of the graph, the union of its cubes is path connected, since
consecutive cubes along a path intersect and each cube is convex.
These unions are pairwise disjoint and compact, so they are precisely
the components of $E^{(n)}$. Thus $\mathcal R_n$ determines $D_n$,
which is $\mathcal F_n$-measurable. For $E\ne\varnothing$, the family
\[
 \mathcal U_n=\{C\cap E\mid C\in\mathcal C(E^{(n)}),\ C\cap E\ne\varnothing\}
\]
covers $E$ and has mesh at most $D_n$. Distinct members are at distance
at least $h_n$, since two disjoint grid cubes of side $h_n$ have a
coordinate gap of at least $h_n$.

\begin{lemma}\label{lem:component-decay}
Let $(K_n)$ be a decreasing sequence of compact sets in a metric
space, each with finitely many components. Then $\bigcap_n K_n$ is totally disconnected
if and only if $\max_{C\in\mathcal C(K_n)}\diam C\to0$ as $n\to\infty$.
\end{lemma}
\begin{proof}
Every nonempty connected subset of $\bigcap_n K_n$ lies in a component
of each $K_n$. If the maximum diameter tends to zero as $n\to\infty$,
every such subset has diameter zero.

Conversely, suppose the maxima do not tend to zero as $n\to\infty$.
Each component of $K_{n+1}$ lies in a component of $K_n$, so the maxima
are nonincreasing. Hence for some $\varepsilon>0$ the sets
$K_n^\varepsilon=\bigcup\{C\in\mathcal C(K_n)\mid\diam C\ge\varepsilon\}$
are nonempty for every $n$. Each is a finite union of compact sets.
A component of diameter at least $\varepsilon$ lies in a component of
at least that diameter at the preceding level, so
$K_{n+1}^\varepsilon\subset K_n^\varepsilon$.
By compactness, choose $x\in\bigcap_n K_n^\varepsilon$.
Let $C_n$ be the component of $K_n$ containing $x$. Then
$\diam C_n\ge\varepsilon$, and $C_{n+1}\subset C_n$ because
$C_{n+1}$ is connected and contains $x$.

Put $C=\bigcap_n C_n$. If $C$ were disconnected, we could write
$C=A\cup B$ with $A,B$ disjoint nonempty compact sets.
Choose disjoint open neighborhoods $U$ of $A$ and $V$ of $B$.
The decreasing compact sets $C_n\setminus(U\cup V)$ have empty
intersection, so $C_n\subset U\cup V$ for some $n$.
Since $C\subset C_n$, the set $C_n$ meets both $U$ and $V$,
contradicting the connectedness of $C_n$. Thus $C$ is connected.

Each $C_n$ is compact, so its diameter is attained. Thus the sets
$\{(y,z)\in C_n\times C_n\mid d(y,z)\ge\varepsilon\}$ are nonempty,
compact, and decreasing. Their intersection contains a pair of distinct
points of $C$, so $\bigcap_n K_n$ is not totally disconnected.
\end{proof}

By Lemma~\ref{lem:component-decay}, $E$ is totally disconnected if and only if
$D_n\to0$ as $n\to\infty$. This event is measurable.

\begin{proposition}\label{prop:component-tail}
Suppose $E$ is almost surely totally disconnected. There is a deterministic
integer $\ell\ge1$ such that for all integers $k\ge0$ and $m\ge1$,
\begin{equation}\label{eq:component-tail}
 \mathbb P\{D_{k+\ell}>\sqrt d\,(m+1)h_k\}\le M^{kd}2^{-m}.
\end{equation}
\end{proposition}
\begin{proof}
Let $k\ge0$, $m\ge1$, and $\ell\ge1$ be integers and write $h=h_k$.
We will choose $\ell$ independently of $k$ and $m$.
For $Q\in\mathcal Q_k$, let $2Q$ be the concentric closed cube of
side $2h$. Say that $Q$ is \emph{crossed} if a connected subset of
$E^{(k+\ell)}\cap 2Q$ meets both $Q$ and $\partial(2Q)$.
The event $B_Q$ that $Q$ is crossed belongs to $\mathcal F_{k+\ell}$.

Consider the graph on all of $\mathcal Q_k$ in which distinct
cubes are adjacent if they intersect. Suppose a component $C$ of
$E^{(k+\ell)}$ has diameter greater than $\sqrt d\,(m+1)h$.
For each $Q\in\mathcal Q_k$ meeting $C$, we have
$\diam(2Q)=2\sqrt d\,h<\diam C$, so $C\setminus 2Q\ne\varnothing$.
Since $C$ is path connected, there is a path in $C$ from a point
of $C\cap Q$ to a point outside $2Q$. The initial segment up to the
first hit of $\partial(2Q)$ lies in $C\cap 2Q$, so $Q$ is crossed.

The subgraph induced by the cubes meeting $C$ is connected.
Otherwise, the union of the cubes in one graph component and the
union of the remaining cubes would be disjoint compact sets, both
meeting $C$ and together covering it. Choose $x,y\in C$ with
$|x-y|>\sqrt d\,(m+1)h$. In the induced subgraph, choose a shortest path
$Q_0,\ldots,Q_t$ with $x\in Q_0$ and $y\in Q_t$. The path is simple.
Put $z_0=x$, $z_{t+1}=y$, and choose $z_i\in Q_{i-1}\cap Q_i$
for $1\le i\le t$. Since $z_i,z_{i+1}\in Q_i$ for $0\le i\le t$,
$|x-y|\le\sum_{i=0}^t|z_i-z_{i+1}|\le(t+1)\sqrt d\,h$.
Thus $t>m$, and $Q_0,\ldots,Q_m$ is a simple path of crossed cubes.

Let $G=\{Z_2=M^{2d}\}$, the event that all cubes through level two
are retained. Since $\mathbb P(G)=p^{M^d+M^{2d}}>0$, the almost sure
convergence $D_n\to0$ as $n\to\infty$ from Lemma~\ref{lem:component-decay}
also holds under $\mathbb P(\,\cdot\mid G)$. Bounded convergence gives
\[
 q_\ell:=\mathbb P\{D_{\ell+2}\ge 1/(2M^2)\mid G\}
 \longrightarrow0\qquad(\ell\to\infty).
\]
We claim that for every $k\ge0$ and every $Q\in\mathcal Q_k$,
\begin{equation}\label{eq:crossing-prob}
 \mathbb P(B_Q\mid\mathcal F_k)\le q_\ell\qquad\text{almost surely}.
\end{equation}
Write $Q=h(u+H)$. The cubes $R=h(v+H)\in\mathcal Q_k$ meeting $2Q$
are precisely those with $\|v-u\|_\infty\le1$. The similarity
\[
 \Phi_Q(x)=M^{-2}(x/h-u+\mathbf 1),\qquad \mathbf 1=(1,\ldots,1),
\]
maps the cubes $R$ to distinct level-two cubes with indices
$v-u+\mathbf 1\in\{0,1,2\}^d$ since $M^2\ge4$.

Fix an atom $A$ of $\mathcal F_k$ with $\mathbb P(A)>0$. On $A$, put
$I=\{\Phi_Q(R)\mid R\in\mathcal R_k,\ R\cap 2Q\ne\varnothing\}$.
Every level-$(k+\ell)$ cube contributing to $E^{(k+\ell)}\cap 2Q$
has a retained level-$k$ ancestor $R$ meeting $2Q$, even if $2Q$ extends
outside $H$. For each such $R$ and $1\le t\le\ell$, $\Phi_Q$ maps
the depth-$t$ descendants of $R$ bijectively onto those of $\Phi_Q(R)$,
preserving the parent relation. Under $\mathbb P(\,\cdot\mid A)$, all
the descendant labels at depths $1,\ldots,\ell$ below these $R$ are
independent Bernoulli variables of parameter $p$.

Under $\mathbb P(\,\cdot\mid G)$, all cubes in the fixed set $I$ are
retained and their descendant labels through depth $\ell$ have the same
product law. Thus the law of $\Phi_Q(E^{(k+\ell)}\cap 2Q)$ under
$\mathbb P(\,\cdot\mid A)$ equals the law under $\mathbb P(\,\cdot\mid G)$
of the random set
\[
 \Phi_Q(2Q)\cap
 \bigcup_{\substack{P\in\mathcal R_{\ell+2}\\
                     P\subset R'\ \text{for some }R'\in I}}P .
\]
The union uses the unique level-two ancestor of each $P$, so shared
faces do not affect this identification. The displayed set is contained
in $E^{(\ell+2)}$. On $B_Q$, a connected subset of $E^{(k+\ell)}\cap 2Q$
meets $Q$ and $\partial(2Q)$ and hence has diameter at least $h/2$.
Its image under $\Phi_Q$ is connected and has diameter at least
$1/(2M^2)$. By the equality in law,
$\mathbb P(B_Q\mid A)\le\mathbb P(D_{\ell+2}\ge1/(2M^2)\mid G)=q_\ell$.
Since $A$ was arbitrary, \eqref{eq:crossing-prob} follows.

Group the cubes $Q=h(u+H)$ by the residue class of $u$ modulo $3$
in each coordinate. For distinct $Q,Q'$ in one class, their indices
differ by at least three in some coordinate. No level-$k$ cube can
therefore meet both $2Q$ and $2Q'$. Given $\mathcal F_k$, each $B_Q$
depends only on descendant labels below the level-$k$ cubes meeting $2Q$,
so the events within each class are mutually independent.
For any fixed simple path of $m$ edges, choose a class containing at
least $(m+1)/3^d$ of its vertices. By conditional independence and
\eqref{eq:crossing-prob}, given $\mathcal F_k$ the probability that
all path vertices in this class are crossed is at most $q_\ell^{(m+1)/3^d}$.
This also bounds the probability that every vertex of the path is crossed.

Since $q_\ell\to0$ as $\ell\to\infty$, choose $\ell$ independently
of $k,m$ so that $(3^d-1)q_\ell^{1/3^d}\le1/2$.
A path has $M^{kd}$ possible
initial vertices and at most $3^d-1$ choices at each step.
If $D_{k+\ell}>\sqrt d\,(m+1)h_k$, all vertices of some simple path
of $m$ edges are crossed. Applying the union bound over these paths
conditionally on $\mathcal F_k$ gives
\[
 \begin{aligned}
 \mathbb P\bigl(D_{k+\ell}>\sqrt d\,(m+1)h_k\mid\mathcal F_k\bigr)
 &\le M^{kd}(3^d-1)^m q_\ell^{(m+1)/3^d}\\
 &\le M^{kd}\bigl((3^d-1)q_\ell^{1/3^d}\bigr)^m
 \le M^{kd}2^{-m}.
 \end{aligned}
\]
Taking expectations proves \eqref{eq:component-tail}.
\end{proof}

\begin{theorem}\label{thm:percolation-upper}
Suppose $E$ is almost surely totally disconnected. There exist a
deterministic constant $A=A(M,d,p)\ge1$ and a random variable $T\ge0$
with $\mathbb E e^{\alpha T}<\infty$ for every $0<\alpha<\log2$.
On a single event of probability one, for all $0<r\le1$,
\begin{equation}\label{eq:additive-random}
 \Delta_E(r)\le Ar(1+\log(1/r)+T),
\end{equation}
and, if $E\ne\varnothing$, $E$ has a one-color $r$-separated cover
whose mesh is bounded by the right-hand side of \eqref{eq:additive-random}.
In particular, $\LN E=0$ almost surely on survival.
\end{theorem}
\begin{proof}
Fix $\ell$ as in Proposition~\ref{prop:component-tail}.
Choose an integer $B$ with $2^B>M^d$. For $k,j\in\mathbb N_0$,
taking $m=Bk+1+j$ in \eqref{eq:component-tail} gives
\[
 \mathbb P\left\{\frac{D_{k+\ell}}{\sqrt d\,h_k}>Bk+2+j\right\}
 \le 2^{-1-j}(M^d2^{-B})^k .
\]
Write $t_+=\max\{t,0\}$ and set
\[
 T=\sup_{k\ge0}\left(\frac{D_{k+\ell}}{\sqrt d\,h_k}-Bk-2\right)_+.
\]
As a countable supremum of measurable functions, $T$ is measurable.
For each integer $j\ge0$, the union bound over $k$ gives
$\mathbb P(T>j)\le 2^{-1-j}/(1-M^d2^{-B})$.
In particular, $T<\infty$ almost surely. Redefine $T$ to be zero
on the exceptional null set. Splitting $\{T>0\}$ into the events
$\{j<T\le j+1\}$ gives, for $0<\alpha<\log2$,
\[
 \mathbb E e^{\alpha T}
 \le1+\sum_{j\ge0}e^{\alpha(j+1)}\mathbb P(T>j)<\infty.
\]

Fix a realization outside this null set. Then
$D_{k+\ell}\le\sqrt d\,h_k(Bk+2+T)$ for every $k\ge0$.

Suppose $E\ne\varnothing$. Given $0<r\le h_\ell/2$, choose the
unique integer $k\ge0$ with $h_{k+\ell+1}/2<r\le h_{k+\ell}/2$.
Distinct members of $\mathcal U_{k+\ell}$ are at distance at least
$h_{k+\ell}\ge2r>r$. Since $h_k=M^{\ell+1}h_{k+\ell+1}<2M^{\ell+1}r$
and $k\le\log(1/r)/\log M$ by $r\le h_k=M^{-k}$, the bound for
$D_{k+\ell}$ gives
\[
 \mesh\mathcal U_{k+\ell}\le D_{k+\ell}
 \le 2\sqrt d\,M^{\ell+1}r
       \left(\frac B{\log M}\log(1/r)+2+T\right).
\]
For $h_\ell/2<r\le1$ the cover $\{E\}$ has mesh at most
$\sqrt d<2\sqrt d\,M^\ell r$. Thus we can take
$A=2\sqrt d\,M^{\ell+1}(B/\log M+2)$.

No $r$-chain in $E$ meets two members of the cover at scale $r$.
Thus the mesh bound gives \eqref{eq:additive-random} for $0<r\le1$.
On extinction, $\Delta_E(r)=0$.

Put $C=A(1+T)$. Since $Ar(1+\log(1/r)+T)\le CrL(r)$ for $0<r\le1$,
Proposition~\ref{prop:basic-logdim} gives one-color control with
exponent one on $S$. Moreover,
$\mathbb E e^{cC}=e^{cA}\mathbb E e^{cAT}<\infty$ for $0<c<(\log2)/A$.
\end{proof}

\begin{corollary}\label{cor:percolation-volume}
Let $0<p<1$. If $d\ge2$ and $E$ is almost surely totally disconnected,
then $E$ is almost surely null permeable.

For every $d\ge1$ with $pM^d>1$, we have $\BD E\le\log(pM^d)/\log M<d$
almost surely on $S$, without any assumption on the components of $E$.
\end{corollary}
\begin{proof}
For a fixed level-$n$ cube to be retained, the $n$ labels on
its ancestral line must all equal one. Summing the probability
$p^n$ over the $M^{nd}$ cubes gives $\mathbb E Z_n=(pM^d)^n$.
Fix $p<\rho<1$. By Tonelli's theorem,
\[
 W_\rho=\sum_{n\ge0}\frac{Z_n}{(\rho M^d)^n},\qquad
 \mathbb E W_\rho=\sum_{n\ge0}(p/\rho)^n<\infty .
\]
On the event $\{W_\rho<\infty\}$, we have
$Z_n\le W_\rho(\rho M^d)^n$ for every $n$. Each point of $E_{h_n}$
is within distance $h_n$ of a point of $E$ in some retained
level-$n$ cube. Enlarging each such cube about its center to side
$3h_n$ therefore covers $E_{h_n}$. Hence
\[
 L(h_n)\vol^d(E_{h_n})
 \le 3^d(1+n\log M)M^{-nd}Z_n
 \le 3^d W_\rho(1+n\log M)\rho^n\longrightarrow0\qquad(n\to\infty).
\]
Since $h_n\downarrow0$ as $n\to\infty$, we obtain
$\liminf_{r\downarrow0}L(r)\vol^d(E_r)=0$.
Suppose $d\ge2$ and $E$ is almost surely totally disconnected.
On the intersection of $\{W_\rho<\infty\}$ with the probability-one
event in Theorem~\ref{thm:percolation-upper}, we also have
$\Delta_E(r)\le A(1+T)rL(r)$ for all $0<r\le1$.
Thus $E$ is almost surely null permeable by Corollary~\ref{cor:log-removal} with $a=1$.

Now suppose $pM^d>1$ and work on $S\cap\{W_\rho<\infty\}$.
Set $t_n=2\sqrt d\,h_n$. For each retained level-$n$ cube meeting
$E$, choose a point of $E$ in that cube. The open $t_n$-ball in
$E$ centered there contains the entire intersection, since the
cube has diameter $t_n/2$. Thus $N(E,t_n)\le Z_n$.
For sufficiently small $r>0$, choose $n$ with $t_{n+1}\le r<t_n<1$. Then
$N(E,r)\le N(E,t_{n+1})\le Z_{n+1}$, whereas
$\log(1/r)>\log(1/t_n)=n\log M-\log(2\sqrt d)>0$. It follows that
\[
 \frac{\log N(E,r)}{\log(1/r)}
 \le\frac{\log W_\rho+(n+1)\log(\rho M^d)}
          {n\log M-\log(2\sqrt d)}
 \longrightarrow\frac{\log(\rho M^d)}{\log M}\qquad(n\to\infty).
\]
Since $n\to\infty$ as $r\downarrow0$, taking the upper limit
on the left gives $\BD E\le\log(\rho M^d)/\log M$.
Choose a deterministic sequence $\rho_i\in(p,1)$ with
$\rho_i\downarrow p$ as $i\to\infty$. On the probability-one event
$\bigcap_i\{W_{\rho_i}<\infty\}$, survival implies
$\BD E\le\log(\rho_i M^d)/\log M$ for every $i$.
Letting $i\to\infty$ gives $\BD E\le\log(pM^d)/\log M$.
\end{proof}

A \emph{nondegenerate continuum} is a compact connected set with at least
two points. For planar Mandelbrot percolation put
\[
 p_c(M)=\inf\{p\in(0,1]\mid \mathbb P(E(M,p)\text{ contains a nondegenerate
 continuum})>0\}.
\]
\begin{corollary}\label{cor:planar-question}
For every integer $M\ge2$ and $0<p<p_c(M)$, planar Mandelbrot percolation
is almost surely null permeable.
\end{corollary}
\begin{proof}
Every nonsingleton component of $E$ is a nondegenerate continuum.
For $p<p_c(M)$, the definition of $p_c(M)$ therefore implies that
$E$ is almost surely totally disconnected. Apply
Corollary~\ref{cor:percolation-volume}.
\end{proof}

\begin{remark}
For fixed $M$ in the plane, take independent uniform random variables
$U_Q$ on $[0,1]$, one for each cube other than $H$, and set
$\xi_Q(p)=\mathbf1_{\{U_Q\le p\}}$. Write $E(p)$ for the resulting
percolation set. For each rational $q\in(0,p_c(M))$,
Theorem~\ref{thm:percolation-upper} and Corollary~\ref{cor:planar-question}
give an event of probability one on which $E(q)$ is null permeable and
there is a finite $C_q$ such that $\Delta_{E(q)}(r)\le C_qrL(r)$
for every $0<r\le1$. Fix a realization in the intersection of these
countably many events. For each $0<p<p_c(M)$, choose a rational
$q$ with $p<q<p_c(M)$. Since $E(p)\subset E(q)$, Definition~\ref{def:null}
gives null permeability of $E(p)$, and
$\Delta_{E(p)}(r)\le\Delta_{E(q)}(r)\le C_qrL(r)$ for $0<r\le1$.
Thus the event is common to all $p$, while the bound may depend on
$p$ and the realization.
\end{remark}

For $0<p<1$, $(Z_k)$ is a Galton--Watson process with offspring law
$\operatorname{Bin}(M^d,p)$ and mean $\mu=pM^d$. Thus
$\theta=\mathbb P(S)>0$ if and only if $\mu>1$.
Suppose $M^{-d}<p<1$. Since the offspring law has bounded support, the
Kesten--Stigum theorem \cite[Theorem~A]{LyonsPemantlePeres1995}
gives $\mu^{-k}Z_k\to W$ almost surely as $k\to\infty$, with
$0<W<\infty$ almost surely on $S$. Put $b=\tfrac12\log\mu>0$.
Almost surely on $S$, $(W/2)e^{bk}\to\infty$ as $k\to\infty$,
so the convergence above gives
\begin{equation}\label{eq:branch-growth}
 Z_k\ge\tfrac12 W\mu^k\ge e^{bk}\qquad\text{for all sufficiently large }k.
\end{equation}
A retained cube \emph{survives} if it has retained descendants at
every subsequent level. Given $\mathcal F_n$, the processes of retained
descendants rooted at distinct retained level-$n$ cubes are independent
copies of the original branching process, since they use disjoint
families of future labels. Each of these cubes therefore survives with
conditional probability $\theta$. For each surviving cube $Q$, nested compactness
of the unions of its retained descendants gives $E\cap Q\ne\varnothing$.
We use survival of $Q$ because a point of $\partial Q$ can also belong to
$E$ through a neighboring cube.

\begin{proposition}\label{prop:sharp-chain}
Suppose $M^{-d}<p<1$. There is a deterministic constant $c=c(M,d,p)>0$
such that, almost surely on $S$, there exists $r_0=r_0(\omega)>0$ with
\begin{equation}\label{eq:chain-lower}
 \Delta_E(r)\ge cr\log(1/r)\qquad(0<r<r_0).
\end{equation}
If $E$ is almost surely totally disconnected, then almost surely on $S$
the least one-color control exponent is one and
$\Delta_E(r)\asymp r\log(1/r)$ as $r\downarrow0$, with deterministic
comparison constants and a possibly random scale threshold.
\end{proposition}
\begin{proof}
Fix integers $1\le j\le n$, and let $e_1$ be the first coordinate vector.
In each retained level-$(n-j)$ cube $Q=a+h_{n-j}H$, consider the row
$R_i=a+h_n(ie_1+H)$, $0\le i<M^j$, of level-$n$ cubes.
Call the row \emph{successful} if all its cubes survive.
For $1\le t\le j$, the depth-$t$ cube below $Q$ containing $R_i$ is
$a+h_{n-j+t}(ue_1+H)$ with $u=\lfloor i/M^{j-t}\rfloor$.
As $i$ runs from $0$ to $M^j-1$, $u$ takes all integer values from $0$ to $M^t-1$.
All $R_i$ are retained exactly when the
labels of these $\sum_{t=1}^j M^t$ cubes all equal one. This event belongs
to $\mathcal F_n$ and has conditional probability $p^{\sum_{t=1}^j M^t}$
given $\mathcal F_{n-j}$. On this event, given $\mathcal F_n$, the $R_i$
survive independently with probability $\theta$ each.
Conditioning first on $\mathcal F_n$ and then on $\mathcal F_{n-j}$
gives the conditional success probability
\[
 a_j=p^{\sum_{t=1}^j M^t}\theta^{M^j}\ge e^{-c_0M^j},\qquad
 c_0=\frac M{M-1}\log(1/p)+\log(1/\theta),
\]
where we used $\sum_{t=1}^j M^t\le M^{j+1}/(M-1)$.
Given $\mathcal F_{n-j}$, the success events for rows in distinct cubes
$Q$ are independent because they depend on disjoint families of descendant labels.

Set $\varepsilon=\min\{1,b/(4c_0)\}$. For each sufficiently large
integer $n$, put $j_n=\lfloor\log_M(\varepsilon n)\rfloor$,
$k_n=n-j_n$, and $m_n=M^{j_n}$.
Then $\varepsilon n/M<m_n\le\varepsilon n$ and $c_0m_n\le bn/4$.
As $n\to\infty$, we have $j_n\to\infty$ and $j_n=O(\log n)$.
Thus we may fix a deterministic $n_0$ such that $1\le j_n\le n/2$
and $m_n\ge4$ for $n\ge n_0$. Then $k_n\ge n/2$.

For $n\ge n_0$, in each retained level-$k_n$ cube take the row just defined with
$j=j_n$. Let $A_n$ be the event that none of these $Z_{k_n}$ rows
is successful. Conditional independence gives
\[
 \mathbb P(A_n\mid\mathcal F_{k_n})=(1-a_{j_n})^{Z_{k_n}}
 \le\exp\bigl(-Z_{k_n}e^{-c_0m_n}\bigr).
\]
Integrating over the $\mathcal F_{k_n}$-measurable event
$\{Z_{k_n}\ge e^{bk_n}\}$ gives
\[
 \begin{aligned}
 \mathbb P(A_n\cap\{Z_{k_n}\ge e^{bk_n}\})
 &=\mathbb E\bigl[\mathbf1_{\{Z_{k_n}\ge e^{bk_n}\}}
                  \mathbb P(A_n\mid\mathcal F_{k_n})\bigr]\\
 &\le\exp\bigl(-e^{bk_n-c_0m_n}\bigr)
 \le\exp\bigl(-e^{bn/4}\bigr).
 \end{aligned}
\]
The last inequality uses $bk_n-c_0m_n\ge bn/2-bn/4$. The bound is summable in
$n$. By the first Borel--Cantelli lemma, almost surely only finitely
many events $A_n\cap\{Z_{k_n}\ge e^{bk_n}\}$ occur.
Since $k_n\to\infty$ as $n\to\infty$, almost surely on $S$ we have
$Z_{k_n}\ge e^{bk_n}$ for all sufficiently large $n$ by
\eqref{eq:branch-growth}. Hence $\mathbb P(S\cap\limsup_{n\to\infty}A_n)=0$.

Put $t_n=2\sqrt d\,h_n$. Let $N$ be the least integer $j\ge n_0$ with
$t_j<e^{-1}$ and a successful row at every level $n\ge j$.
Set $N=\infty$ if no such $j$ exists. For $j\ge n_0$ with $t_j<e^{-1}$,
$\{N\le j\}=\bigcap_{n\ge j}A_n^c$, so $N$ is measurable.
Since $t_n\downarrow0$ as $n\to\infty$, $N<\infty$ almost surely on $S$.

Fix a realization in $S$ with $N<\infty$. For each $n\ge N$, choose
a successful row. Each $R_i$ survives, so choose $x_i\in E\cap R_i$
for $0\le i<m_n$.
Consecutive points differ by at most $2h_n$ in the first coordinate
and by at most $h_n$ in each other coordinate. Thus
$|x_{i+1}-x_i|\le\sqrt{d+3}\,h_n\le t_n$.
Hence $x_0,\ldots,x_{m_n-1}$ is a $t_n$-chain in $E$.
The first coordinates of $x_0$ and $x_{m_n-1}$ differ by at least
$(m_n-2)h_n$. Since $m_n\ge4$ and $m_n>\varepsilon n/M$,
\[
 \Delta_E(t_n)\ge|x_{m_n-1}-x_0|
 \ge(m_n-2)h_n\ge\frac{\varepsilon n}{2M}h_n.
\]

For $0<r<t_N$, choose $n\ge N$ with $t_{n+1}\le r<t_n$.
By monotonicity of $\Delta_E$ and the bound at level $n+1$,
\[
 \Delta_E(r)\ge\Delta_E(t_{n+1})
 \ge\frac{\varepsilon(n+1)}{2M}h_{n+1}
 \ge\frac{\varepsilon n}{2M^2}h_n.
\]
On the other hand, $t\mapsto t\log(1/t)$ is increasing on
$(0,e^{-1})$, so
\[
 r\log(1/r)\le t_n\log(1/t_n)
 =2\sqrt d\,h_n\bigl(n\log M-\log(2\sqrt d)\bigr)
 \le 2\sqrt d\,n h_n\log M.
\]
Combining these bounds proves \eqref{eq:chain-lower} with deterministic
$c=\varepsilon/(4\sqrt d\,M^2\log M)$ and random threshold $r_0=t_N$.

Suppose $E$ is almost surely totally disconnected. For $0<r<e^{-(1+T)}$
we have $1+T<\log(1/r)$. Thus \eqref{eq:chain-lower} and
\eqref{eq:additive-random} give, almost surely on $S$,
\[
 cr\log(1/r)\le\Delta_E(r)\le2Ar\log(1/r)
 \qquad\bigl(0<r<\min\{r_0,e^{-(1+T)}\}\bigr).
\]
Theorem~\ref{thm:percolation-upper} gives one-color control with exponent
one almost surely on $S$. On the same event, for every $0\le a<1$,
\eqref{eq:chain-lower} gives $\Delta_E(r)/(rL(r)^a)\to\infty$
as $r\downarrow0$. Lemma~\ref{lem:chain} thus excludes every such $a$.
\end{proof}

Theorem~\ref{thm:percolation-upper}, Corollary~\ref{cor:percolation-volume},
and Proposition~\ref{prop:sharp-chain} prove Theorem~\ref{main:application}\textup{(ii)}.

\begin{proposition}\label{prop:classical-percolation}
Suppose $M^{-d}<p<1$. Then $\DN E=d$ almost surely on $S$.
If $E$ is almost surely totally disconnected, then $\LN E=0$
almost surely on $S$.
\end{proposition}
\begin{proof}
Fix $j\ge1$. Following the construction in the proof of
\cite[Lemma~6.7]{FraserMiaoTroscheit2018}, we call a retained cube $Q$
\emph{successful at depth $j$} if all its depth-$j$ descendants survive.
Given $\mathcal F_k$, the success events for distinct retained level-$k$
cubes are independent because they use disjoint families of labels.
For a retained level-$k$ cube, retaining all depth-$j$ descendants
requires all $\sum_{t=1}^j M^{dt}$ labels through depth $j$ below it
to equal one. Given $\mathcal F_{k+j}$, the $M^{dj}$ descendants at
depth $j$, if retained, survive independently with probability $\theta$
each. Thus the conditional success probability given $\mathcal F_k$ is
$\pi_j=p^{\sum_{t=1}^j M^{dt}}\theta^{M^{dj}}>0$.

Let $B_j$ be the event that no retained cube at any level is
successful at depth $j$. On $B_j$, all $Z_k$ trials at level $k$
fail, so $\mathbb P(B_j\mid\mathcal F_k)\le(1-\pi_j)^{Z_k}$.
Since $\{Z_k\ge e^{bk}\}\in\mathcal F_k$, integrating the conditional
bound over this event gives
\[
 \begin{aligned}
 \mathbb P(S\cap B_j)
 &\le\mathbb P(S\cap\{Z_k<e^{bk}\})
      +\mathbb P(B_j\cap\{Z_k\ge e^{bk}\})\\
 &\le\mathbb P(S\cap\{Z_k<e^{bk}\})
      +(1-\pi_j)^{\lfloor e^{bk}\rfloor}.
 \end{aligned}
\]
As $k\to\infty$ with $j$ fixed, \eqref{eq:branch-growth} gives
$\mathbf1_{S\cap\{Z_k<e^{bk}\}}\to0$ almost surely. The first term
in the last bound tends to zero by bounded convergence and the second
because $\pi_j>0$ and $b>0$. Hence $\mathbb P(S\cap B_j)=0$ for
each $j$, so $\mathbb P(S\cap\bigcup_{j\ge1}B_j)=0$.

Fix a realization in $S\setminus\bigcup_{j\ge1}B_j$.
For each $j$, choose a cube $Q^{(j)}=z_j+h_{k_j}H$ of some level
$k_j$ that is successful at depth $j$. The similarity
$\iota_j(x)=z_j+h_{k_j}x$ maps the cubes in $\mathcal Q_j$ bijectively onto
the level-$(k_j+j)$ descendants of $Q^{(j)}$.
Every such descendant survives and hence meets $E$. Thus
$F_j=\iota_j^{-1}(E\cap Q^{(j)})$ meets every cube in $\mathcal Q_j$.
Since each cube in $\mathcal Q_j$ has diameter $\sqrt d\,M^{-j}$,
$\sup_{x\in H}d(x,F_j)\le\sqrt d\,M^{-j}\to0$ as $j\to\infty$.
For $x,y\in F_j$ we have $|\iota_j(x)-\iota_j(y)|=h_{k_j}|x-y|$.
Apply Lemma~\ref{lem:dense-approx} to the restrictions
$\iota_j|_{F_j}:F_j\to E$ to obtain $\DN H\le\DN E$.
The reverse inequality follows from $E\subset H$.
Proposition~\ref{prop:euclidean-dimensions} gives $\DN H=d$.
The second assertion follows from Theorem~\ref{thm:percolation-upper}.
\end{proof}

\section*{Acknowledgments}
The author thanks OpenAI for providing ChatGPT for Academic Researchers. The GPT-6, GPT-6.2, and GPT-6.3 models were used to assist with the preparation of this manuscript.
The author reviewed and revised the mathematical content and takes full responsibility for the final manuscript.

\bigskip
\noindent\textsc{Mathematical Institute, Tohoku University}\\
Sendai 980-8578, Japan\\
\textit{Email address:} \texttt{fukano.ryo.t5@dc.tohoku.ac.jp}

\end{document}